\documentclass{amsart}

\usepackage[margin=2cm]{geometry}

\usepackage{microtype}
\usepackage{amssymb}
\usepackage{algorithm}
\usepackage{algpseudocode}
\usepackage{booktabs}
\usepackage{graphicx}
\usepackage{fancyvrb}
\usepackage{url}
\usepackage{pgfplots}
\usepackage[hidelinks]{hyperref}
\pgfplotsset{compat=1.18}

\definecolor{dnBlue}{HTML}{094C94}
\definecolor{dnRust}{HTML}{B23A13}
\definecolor{dnInk}{HTML}{171C26}
\definecolor{dnSlate}{HTML}{425D65}
\definecolor{dnSteel}{HTML}{78969E}
\definecolor{dnPale}{HTML}{DFECEF}
\definecolor{dnFrame}{HTML}{47515A}
\definecolor{dnGrid}{HTML}{DCE4E7}
\pgfplotsset{
  dn axis/.style={
    scale only axis,width=0.375\linewidth,height=6.15cm,
    axis line style={dnFrame,line width=0.6pt},
    tick pos=left,tick align=outside,major tick length=3pt,
    tick style={black,line width=0.6pt},tick label style={font=\small},
    minor tick length=0pt,ymajorgrids=true,grid style={dnGrid,line width=0.55pt},
    unbounded coords=jump,legend cell align=left,legend columns=-1,
    legend style={at={(1.15,1.035)},anchor=south,draw=none,fill=none,
      font=\normalsize,/tikz/every even column/.append style={column sep=9pt}},
    legend image code/.code={\draw[##1,mark repeat=2,mark phase=2]
      plot coordinates {(0pt,0pt) (10pt,0pt) (20pt,0pt)};}},
  dn right/.style={at={(#1.south east)},anchor=south west,xshift=0.1125\linewidth},
  dn jit/.style={dnBlue,line width=1.6pt,mark=*,mark size=2pt,
    mark options={solid,fill=dnBlue,draw=white,line width=0.55pt}},
  dn baseline/.style={dnRust,line width=1.5pt,dash pattern=on 4.5pt off 3pt,
    mark=square*,mark size=2pt,mark options={solid,fill=white,line width=1pt}},
  dn reuse/.style={dnSlate,line width=1.6pt,line cap=round,
    dash pattern=on 0.3pt off 3pt,mark=triangle*,mark size=3pt,
    mark options={solid,fill=dnSlate,draw=white,line width=0.55pt}},
  dn span/.style={dnInk,line width=1.4pt,mark=*,mark size=3.35pt,
    mark options={solid,fill=white,line width=1pt}},
  dn wait/.style={dnSteel,line width=1.6pt,dash pattern=on 7pt off 2pt on 1.5pt off 2pt,
    mark=diamond*,mark size=4pt,mark options={solid,fill=white,line width=1.2pt}}}

\algrenewcommand{\algorithmicrequire}{\textbf{Input}}
\algrenewcommand{\algorithmicensure}{\textbf{Output}}

\floatstyle{ruled}
\newfloat{task}{htbp}{lotask}
\floatname{task}{Task}

\newtheorem{proposition}{Proposition}[section]
\newtheorem{lemma}[proposition]{Lemma}
\theoremstyle{definition}
\newtheorem{definition}[proposition]{Definition}

\title[Deductive Numerics]{Deductive Numerics: Mathematical Reasoning\\
  as a Computational Resource}
\author{Michael Feischl}
\author{Stefan Neumann}

\thanks{\textit{Michael Feischl}, Institute of Analysis and Scientific
Computing, TU Wien, Wiedner Hauptstra\ss e~8--10, 1040 Vienna, Austria
(\texttt{michael.feischl@asc.tuwien.ac.at}).}
\thanks{\textit{Stefan Neumann}, Institute of Information Systems
Engineering, Faculty of Informatics, TU Wien, Erzherzog-Johann-Platz~1,
1040 Vienna, Austria (\texttt{stefan.neumann@tuwien.ac.at}).}
\thanks{\textit{Funding.} MF acknowledges support from the
Deutsche Forschungsgemeinschaft (DFG, German Research Foundation) under
Project-ID~258734477 -- SFB~1173, the Austrian Science Fund (FWF)
through the special research program \emph{Taming complexity in PDE
systems} (SFB~F65) and projects I6667-N and P36150, and the European
Research Council (ERC) through the project OPTIMAL (grant agreement
No.~101125225). SN acknowledges funding from the Vienna Science and Technology Fund (WWTF) Grant ID: 10.47379/VRG23013.\\
AI assisted with literature searches, writing, programming and
technical details of the proofs. The main ideas and arguments are human.}

\begin{document}

\begin{abstract}
Since the advent of computational mathematics, matrix--vector multiplication, the solution of linear systems, random
number generation, and Fourier transforms have been standard building blocks
of numerical algorithms.
Given the recent advances in large language models, we propose to treat mathematical reasoning itself as another basic building block, i.e., as a function call. In \emph{deductive numerics}, an algorithm draws on its input
and intermediate results to formulate and prove mathematical statements
at run time. It can use these proofs to certify error bounds, decide which
branch to take, or simplify the remaining problem. We demonstrate theoretically and empirically that deductive numerics can achieve significant speedups over classical numerical algorithms.
\end{abstract}

\maketitle
\enlargethispage{5pt}

\section*{Introduction}

Suppose an adaptive finite element method is about to refine the mesh
because its upper bound on the error is twice the prescribed tolerance.
Is another solve necessary? A numerical analyst might see how to halve
the bound for this particular equation and approximation. Could the
algorithm itself find and use such a proof?

Hardcoded mathematical reasoning is already part of many numerical methods. For instance, the line search in Newton method uses the derivative to guarantee a decrease in the objective function. Adaptive finite element methods are another example, which use the computed solution
to decide where to refine the mesh~\cite{BCNV,CFPP}. With
D\"orfler marking~\cite{Doerfler}, for example, the marked elements must account
for at least a prescribed fraction of the sum of the squared local
error indicators. The same estimator can help determine when to
stop the iterative solver on the current mesh~\cite{BFMPS}.
In these methods, the decision rules are fixed
in advance. Ideally, the solver would use the computed solution to
derive a sharper error bound, perhaps by an argument the designer
had not anticipated or is not available in general but only in the particular problem instance. To justify stopping or to mark elements, it suffices to prove the
bound for the current approximation, even if it fails in general.

Programs have long been able to use automated theorem provers for
formally stated goals~\cite{PB}. In our view, dramatic advances in
artificial intelligence have now made it practical
for the first time to ask a general-purpose reasoning model for a
mathematical proof with a single function call. For instance, if $u_h$
approximates $u$ and $\varepsilon$ is the prescribed tolerance, the
solver might ask the reasoning model \emph{Can you prove that
$\|u-u_h\|\leq\varepsilon$?} In pseudocode, we write
\[
  \text{reply}\gets\operatorname{Prove}\bigl(
  \text{problem description},\,u_h,\,\|u-u_h\|\leq\varepsilon\bigr).
\]
The problem description can include the source code defining the data,
and the solver can pose the question in ordinary mathematical language.
We use the term \emph{proof} in a broad sense. A proof may consist
of a mathematical argument or of data from which a prescribed
verification procedure can establish the claim. We call such data
a \emph{certificate}.

We call this approach \emph{deductive numerics} or, more informally,
\emph{adaptivity on steroids}. In principle, the solver can draw on the
full power of mathematical reasoning to decide how to proceed. In our
example, it can refine the mesh while the model searches for a proof.
If the solver verifies the sharper bound in time, it can return the
previous approximation and dispense with the next solve. If the
argument fails verification or no reply arrives, the method proceeds
as usual.

We see this as the beginning of a new branch of computational
mathematics. \emph{When is it cheaper to prove that a computation
is unnecessary than to carry it out?} \emph{How much should a solver reason about its own intermediate results?}
It also matters when the solver asks the question. Before the first
solve, we do not yet know whether we need
to improve the error bound by a factor of two or by a factor of a
hundred. After the next solve, the proof may have lost its value.

To distinguish between classical numerical algorithms and deductive numerics, we introduce two models of reasoning:
\emph{Pre-execution reasoning} (PRE) includes all mathematical
reasoning carried out before a run, whether by humans or by
automated systems. This would for example include all numerical analysis research that took place
before the execution of an algorithm.
\emph{Just-in-time reasoning} (JIT) uses automated reasoning that takes place during the run and
can draw on intermediate results. In our example, deriving the
original estimator is part of PRE. The solver uses JIT to prove
a sharper bound for the computed approximation.

We provide theoretical and experimental arguments in favor of deductive numerics. We first model JIT by showing that
under explicit assumptions on the available information and proof
reuse, there are problem families for which PRE alone requires a
proof library of exponential size, whereas JIT needs only
polynomially many reasoning bits per run. 

Since proof length in bits is not a good indicator of how hard it is to find the proof, we investigate a more concrete problem:  How can JIT adapt the step length of an iterative
method to the local smoothness of a function. For a class of piecewise
rational functions, we show that reasoning about their local smoothness can be done efficiently and restricting the analysis to a smaller
neighborhood of the current iterate can then yield sharper derivative
bounds at lower cost.

In optimization, proving that parts of the search domain contain
no minimizer can save enough costly evaluations to pay for finding
and checking the proof. Of course, if the argument is known in
advance, checking it
directly can be much faster than asking a model to rediscover it.
We therefore also study \emph{Reuse}, where the solver checks a
reply from an earlier JIT run against the current data without
asking the reasoning model again.

Experimentally, we show that JIT can give significant speedups compared to classical algorithms.
In Section~\ref{sec:newton-step}, we consider a Newton's method where JIT proposes the optimal step-size based on local features of the objective function thereby reducing work dramatically. 

In an adaptive finite element experiment of Section~\ref{sec:afem},
we ask the reasoning model to find a flux that yields a sharper error bound.

In a PDE constrained optimization  experiment in Section~\ref{sec:optimization}, JIT cuts the baseline search
time by a significant factor.
With Reuse, the speedup is even larger.

Finally, in the Navier--Stokes
experiment of Section~\ref{sec:flow}, JIT more than halves the running time and Reuse reduces
it by roughly a factor of ten.

\subsection*{Related work}
McConnell et al.~\cite{MMNS} surveyed certifying algorithms and
developed a general framework for them. Along with its answer,
a certifying algorithm returns a certificate that allows the user to
verify the answer independently. In Section~\ref{sec:just-in-time},
we apply this idea to individual decisions during a computation.
For instance, in the finite element example above, a proof of
$\|u-u_h\|\leq\varepsilon$ justifies stopping on the current mesh.
Schmidhuber~\cite{Schmidhuber} proposed a more general use of proofs
during execution. His G\"odel machine can use information about its
current state to prove that a change to its program would increase
its expected utility.

In their work on knowledge compilation, Darwiche and Marquis~\cite{DM}
studied how compactly a logical formula can be represented if certain
questions about it are to be answered efficiently. A similar question
arises when we prepare proofs in advance. In Section~\ref{sec:advantage},
we compare the number of bits needed to store a PRE proof library
covering all execution paths with the worst-case total length of
the proofs JIT needs along a single path.

Two recent papers on mixed-integer programming illustrate the
distinction between PRE and JIT. Sun et al.~\cite{NSCG} used a language
model to derive families of cutting planes and algorithms for selecting
violated cuts. The choice of cuts depends on the current fractional
solution. The proof that every cut returned is valid and separates
that solution is checked once in Lean before execution. In our
terminology, this is automated PRE.

In concurrent work, Bai, Hu and Chen~\cite[Section~3.3]{RIFT} developed
a particular instance of JIT for mixed-integer programming.
While a conventional solver continues its search, a language model
tries to prove that the best solution found so far is within the
prescribed tolerance of the optimum. 
They give experimental evidence of JIT advantage for their particular application, while we study a more general form of JIT and discuss under which assumptions JIT can achieve
an exponential advantage over PRE in terms of total proof length.

In logic-based Benders decomposition, Hooker and Ottosson~\cite{HO}
used a proof of a bound for one choice of the decision variables
to derive bounds for other choices.
Mu\~noz and Stolpe~\cite{MS} used generalized Benders decomposition
to minimize compliance in topology optimization. Solving the
equilibrium equations for one design gave them lower bounds on the
compliance of many other designs. 

Yang et al.~\cite{OPRO} proposed using a language model to decide
where to evaluate the objective function next, given the results of
previous evaluations. In Section~\ref{sec:optimization}, we use a
language model to determine which evaluations we can skip. The
model proposes test functions based on the first computed temperature
field, and the optimizer checks in exact arithmetic which designs
the resulting bounds exclude.

Fanaskov, Rudikov and Oseledets~\cite[Section~2.2]{FRO} trained a
neural network to predict an auxiliary field from the PDE data and
an approximate solution. This field yields a computable upper bound
on the error. In Section~\ref{sec:afem}, we ask a general-purpose
reasoning model to construct a formula for such a field from the
current finite element solution. The resulting bound determines
whether to refine the mesh and which elements to mark.

Cao et al.~\cite{LLM2Cert} proposed LLM2Cert to construct and verify
certificates for dynamical systems. For instance, a language model
proposes a Lyapunov function and an automated theorem prover checks
the inequalities needed to establish stability. In this setting,
finding a certificate is itself the computational goal. We study
a general class of numerical algorithms that use proofs based on
intermediate results to guide the rest of the computation. In
particular, we ask when the numerical work saved by such a proof
outweighs the cost of finding and verifying it.

\section{Numerical algorithms with just-in-time reasoning}
\label{sec:just-in-time}

An intermediate result of a numerical algorithm can determine both what to compute next and what
to try to prove. In JIT, the algorithm uses such a result
to formulate a mathematical question for the reasoning model.

\subsection{Input and computational goal}
Let $x$ denote the problem data and let $G(x,y)$ express the condition
that a result $y$ must satisfy. For instance, if $u(x)$ is the exact
solution and $\varepsilon>0$ is a prescribed tolerance, the goal may be
\[
  G(x,y) \quad\Longleftrightarrow\quad \|u(x)-y\|\leq\varepsilon.
\]
The algorithm need not be able to evaluate $G$ directly. A computable
upper bound on the error may suffice to establish $G(x,y)$.

We assume that the input comes with a description that the reasoning
model can inspect. For instance, when minimizing a function $f$ by
Newton's method in Section~\ref{sec:newton-step}, we give the model
access to the formula for $f$. The derivatives at the current
iterate determine the Newton direction. To choose the step length,
we would also like to know how large the curvature can be along
the proposed step. A formula or the source code of $f$ allows the
model to reason about the function even at points where the
algorithm has yet to evaluate it.

\subsection{JIT in parallel with numerical computation}
Let $N$ be a numerical method whose stopping criterion guarantees
$G$, and let $s_k$ denote its state after $k$ steps. At selected
steps, the algorithm formulates a question $q_k$ and copies the
relevant data from $s_k$ into a record $d_k$. For Newton's method,
we may ask the reasoning model \emph{How far can we move in the Newton direction while
guaranteeing a sufficient decrease of $f$?} The record $d_k$ then
contains the current iterate and the derivatives computed there.

The algorithm sends $q_k$ and $d_k$ along with the input and goal to
a reasoning model $\mathcal R$. If $\mathcal R$ is a large language
model, $q_k$ can be a formula, plain text, or a combination of both.
Numerical work that is independent of the reply can proceed in parallel
with the proof search.
\begin{align*}
  \text{Numerical computation} \qquad
    & s_{k+1} = N_k(x,s_k), \quad s_{k+2} = N_{k+1}(x,s_{k+1}), \quad \ldots \\
  \text{Mathematical reasoning (JIT)} \qquad
    & r_k = \mathcal{R}(x,G,d_k,q_k).
\end{align*}
Here $N_i$ denotes the numerical step chosen at stage $i$. The
reply $r_k$ must have a structure that the numerical algorithm can
process. For Newton's method, the model can, e.g., propose a step length
together with a bound on the curvature in a neighborhood of the
current iterate.

\subsection{A blueprint algorithm}
In Algorithm~\ref{alg:blueprint}, $\mathcal P$ denotes the set of
pending questions together with their data. Each element $(d,q)$
consists of a question $q$ to the reasoning model and a copy $d$ of
the intermediate results sent with it. The solver adds $(d,q)$ to
$\mathcal P$ when it sends the question through the asynchronous API
and removes the pair when it retrieves the reply. Replies may arrive
in any order.

\begin{algorithm}[H]
  \caption{Blueprint for a numerical algorithm with JIT running in parallel}
  \label{alg:blueprint}
  \begin{algorithmic}[1]
    \Require Problem data $x$, goal $G$, numerical method $N$, reasoning model $\mathcal R$
    \Ensure A result $y$ satisfying $G(x,y)$
    \State Initialize the numerical state $s$ of $N$ for $(x,G)$ and set $\mathcal P\gets\emptyset$\label{line:initialize}
    \While{the numerical stopping criterion is not satisfied}
      \ForAll{$(d,q)\in\mathcal P$ for which a reply is available}
        \State Retrieve the reply $r$ and remove $(d,q)$ from $\mathcal P$\label{line:poll}
        \If{$d$ and $r$ yield a candidate $y$ and a proof of $G(x,y)$ that passes verification}
          \State \Return $y$\label{line:certified}
        \ElsIf{$r$ proposes an update that is admissible in the current state $s$}
          \State Incorporate the new bound, branch choice, or simplification into $s$\label{line:update}
          \State \textbf{if} the numerical stopping criterion is satisfied \textbf{then} \Return the result stored in $s$\label{line:recheck}
        \EndIf
      \EndFor
      \If{the algorithm selects a new question $q$ at state $s$}\label{line:question}
        \State Copy the intermediate results relevant to $q$ from $s$ into $d$
        \State $\Call{AskAsync}{\mathcal R,x,G,d,q}$
        \State $\mathcal P\gets\mathcal P\cup\{(d,q)\}$\label{line:record}
      \EndIf
      \State $s\gets\Call{NumericalStep}{N,x,s}$\label{line:step}
    \EndWhile
    \State \Return the numerical result stored in $s$\label{line:ordinary}
  \end{algorithmic}
\end{algorithm}

When the solver asks its next question in
lines~\ref{line:question}--\ref{line:record} depends on what the
numerical steps in line~\ref{line:step} reveal. For example, we
could ask for a global curvature bound as soon as $f$ is given.
Once we have computed the Newton direction, we can restrict the
question to a neighborhood of the current iterate. A sharper local
bound may then allow a longer step.

\subsection{Using a reply}
When the algorithm retrieves a reply in line~\ref{line:poll}, it
first checks whether the reply and the stored data suffice to prove
$G(x,y)$ for some $y$. For instance, a verified error bound may show
that an earlier approximation already meets the prescribed tolerance.
The algorithm can then return that approximation in
line~\ref{line:certified}.

Often the proof justifies a single decision in the computation.
In Newton's method, a verified curvature bound and Taylor's theorem
give a lower bound on the decrease of $f$ before we evaluate $f$ at
the trial point. The solver can accept the proposed step length
in line~\ref{line:update} if the bound covers the step from the
current iterate and the guaranteed decrease is sufficient.

In general, an update must preserve the validity of the numerical
method and its stopping criterion. The algorithm checks this
criterion again in line~\ref{line:recheck}. If no reply proves
useful, the numerical method proceeds as usual and returns its
result in line~\ref{line:ordinary}.

\section{When does JIT have an advantage over PRE?}
\label{sec:advantage}
In this section, we show that JIT can have an exponential advantage
over PRE. Ideally, we would quantify this advantage by comparing the
total computational work required to achieve the same goal. We
investigate this question experimentally in
Sections~\ref{sec:newton-step}--\ref{sec:flow}. Here, we first focus on one
aspect of this comparison, namely the \emph{total proof length}
required to justify the decisions made by an algorithm. This allows
us to isolate the advantage of knowing which mathematical arguments
are needed during execution.

Measuring proof length alone disregards several aspects of JIT.
For example, it may be faster to take a step that is already known
to yield a sufficient decrease than to wait for a proof that a
longer step is admissible. Nevertheless, the following analysis
provides a first rigorous argument for the potential advantage of JIT.

Note that the mere existence of exponentially many execution paths of an algorithm does not by
itself imply that PRE is inefficient. For example, in
Newton's method a single global curvature bound may suffice to
justify the choice of step length at every iterate. The same
argument then applies to many different sequences of iterates.
Thus $n$ binary decisions can yield $2^n$ paths that share one proof.
How large a proof library does PRE need to cover \emph{all} possible paths?
How much must JIT prove along \emph{one} path in the worst case?

\subsection{Measuring proof length}
Consider a family of problems with instances $x\in X_n$ of size $n$
and computational goal $G(x,y)$. Write $x=(p,z)$, where $p$ is known
before execution and $z$ becomes available in stages. For example,
$p$ may include the source code of a function and $z$ a sequence of
measurements at which the function is to be evaluated.

We compare PRE and JIT within a common \emph{computational framework}.
It specifies when each observation becomes available, which numerical
operations are permitted and how much numerical work is allowed
before and during execution. If the entire input
were known in advance and preprocessing were unrestricted,
PRE could simulate a deterministic JIT algorithm and prepare exactly
the proofs needed for that run.

The framework also specifies which claims require a proof, how
proofs are encoded and verified, and how they may be reused.
In particular, it determines whether a proof with parameters may
be specialized by substitution.

Note that the distinction between JIT and PRE is not about adaptive vs. non-adaptive information, which is
classical in numerical analysis~\cite{NW}. Both methods may adapt
their numerical steps. The thing that varies is when they may construct new proofs.

\begin{itemize}
  \item \emph{PRE.} A proof library prepared from $p$ alone
    must cover every admissible continuation $z$. During execution
    the algorithm may select and reuse its contents as permitted
    by the framework.
  \item \emph{JIT.} In addition to the proofs prepared before execution,
    the algorithm may construct new proofs from observations and
    intermediate results.
\end{itemize}

Let $\Pi_A(x)$ denote the collection of all proofs that algorithm $A$
prepares before or during its run on input $x$, including proofs
built into $A$ and those that the run never uses. We write
$|\Pi_A(x)|$ for the \emph{total proof length}, measured in bits
under the prescribed encoding.
A proof shared by several steps is counted only once.

For each regime
$b\in\{\mathrm{PRE},\mathrm{JIT}\}$, let $\mathcal A_b$ consist of all
admissible algorithms that meet the same goal on every instance.
Define
\[
  C_b(n)=\inf_{A\in\mathcal A_b}\ \sup_{x\in X_n} |\Pi_A(x)|.
\]
The infimum ranges over numerical methods as well as reasoning
strategies. 

\begin{definition}[Exponential advantage in total proof length]
\label{def:advantage}
Within this framework, JIT has an \emph{exponential advantage over PRE}
for a problem family if there exist constants $c,C>0$ and $d\geq0$
such that, for all sufficiently large $n$,
\[
  2^{cn}\leq C_{\mathrm{PRE}}(n)<\infty,
  \qquad
  C_{\mathrm{JIT}}(n)\leq C n^d.
\]
We require one JIT algorithm to attain the polynomial bound
for all such $n$.
\end{definition}

This definition measures total proof length. It leaves open how
much time it takes to find and verify the proofs. We return to the
cost of finding proofs in Sections~\ref{sec:speculation}
and~\ref{sec:local-regularity}. In particular, the
overlap of numerical work and reasoning in Algorithm~\ref{alg:blueprint}
is a separate source of potential savings in elapsed time.

In the following two subsections, we give theoretical results that demonstrate a potential 
exponential advantage of deductive numerics. We use different proof systems and artificial algorithms that model a deductive numerics algorithm performing JIT reasoning during execution.

The basic assumption is that PRE and JIT can both consult the same mathematical
reasoning model. PRE must prepare proofs that cover all possible paths
before the computation begins. JIT can wait until an intermediate result
reveals which argument is needed and then ask the model for precisely
that argument. The main difference between the following two sections is what the assumed reasoning model can reply and what counts as a proof.

\subsection{Algorithm speedup in a restricted proof system}
In our first example, asking the reasoning model for an argument
amounts to constructing an affine lower bound for a function on a cube.
The bound must hold throughout the cube, but it need only be accurate
at one vertex. JIT can wait until that vertex is known.
We deliberately restrict the proof system to libraries of affine lower
bounds to keep the argument elementary. Section~\ref{sec:axioms}
considers a more general proof system.

For each dimension $n\geq1$, we fix $p=(n,f)$, where
$f(t)=\|t\|_2^2$ on $[0,1]^n$. The set of instances is
\[
  X_n=\{(p,z):z\in\{0,1\}^n\}.
\]
Thus only the vertex $z=(z_1,\ldots,z_n)$ varies among the $2^n$
instances. We know $p$ in advance and observe $z$ one coordinate
at a time during execution.
Task~\ref{task:affine} is to find an affine minorant $\ell$ of $f$ on
the cube that additionally satisfies $f(z)-\ell(z)\leq 1/8$ at the
observed vertex $z$. Each library entry is an affine function with
fixed rational coefficients satisfying $\ell(t)\leq f(t)$ for all
$t\in[0,1]^n$. The algorithm must return one such entry, whose
coefficients suffice as a proof. The verifier checks the global
lower bound by minimizing
the separable quadratic $f-\ell$ one coordinate at a time and
checks the prescribed accuracy at $z$.

We store all $n+1$ rational coefficients of each entry separately,
with no sharing between entries. We use a binary encoding of numerator
and denominator with at least one bit per coefficient.
With PRE, the algorithm may select an entry after observing $z$, but
it may neither construct a new entry nor substitute $z$ into a formula
for the coefficients. With JIT, it may construct an entry from $z$.
Both methods have a polynomial budget for numerical work
during execution and direct access to entries indexed by $z$.

\begin{task}[H]
  \caption{Finding an affine minorant accurate at a given vertex}
  \label{task:affine}
  \begin{algorithmic}[1]
    \Require $p=(n,f)$ known in advance, with $f(t)=\|t\|_2^2$ on $[0,1]^n$
    \Ensure An affine minorant $\ell$ of $f$ on $[0,1]^n$ with rational coefficients and $f(z)-\ell(z)\leq 1/8$
    \For{$k=1,\ldots,n$}
      \State Observe $z_k\in\{0,1\}$
    \EndFor
    \State \Return $\ell$
  \end{algorithmic}
\end{task}

\begin{proposition}
In this proof system the smallest PRE library contains $2^n$ affine minorants,
whereas JIT needs only one per run. For every $n\geq1$, the optimal
proof lengths in bits satisfy
\[
 C_{\mathrm{PRE}}(n)\geq (n+1)2^n,\qquad C_{\mathrm{JIT}}(n)\leq Kn,
\]
where $K$ depends only on the binary encoding.
\end{proposition}

\begin{proof}
Suppose one minorant meets the tolerance at two distinct vertices $u,v$.
By affinity, at their midpoint $m=(u+v)/2$ we obtain
\[
  \ell(m)-f(m)
  \geq \frac{f(u)+f(v)}{2}-\frac18-f(m)
  =\frac{\|u-v\|_2^2}{4}-\frac18>0,
\]
contradicting $\ell\leq f$. Since $p$ is the same for all $2^n$
vertices $z$, a single PRE library must contain a distinct minorant
for each of them. Each entry takes at least
$n+1$ bits, so PRE requires at least $(n+1)2^n$ bits. Even with JIT,
the output requires at least one entry.

After observing $z$, the JIT algorithm constructs
\[
  \ell_z(t)=2\langle z,t\rangle-\|z\|_2^2.
\]
The identity $f(t)-\ell_z(t)=\|t-z\|_2^2$ proves global validity and
equality at $z$. Each of the $n$ slopes is either $0$ or $2$ and
can be stored in a fixed number of bits. The constant term $-\|z\|_2^2$ is an
integer between $-n$ and $0$, so its absolute value has at most $n$
binary digits. Including signs and denominators, the entire entry
therefore takes at most $Kn$ bits.
\end{proof}

The restriction on the proof system is essential. If we allow a free
parameter $z$, PRE can store a proof of the identity
$f(t)-\ell_z(t)=\|t-z\|_2^2$ and substitute the observed vertex
during execution. This single polynomial-size proof
covers all $2^n$ vertices, and the exponential gap disappears.
This dependence on the representation and its permitted operations
is also central to knowledge compilation~\cite{DM}.

\subsection{Algorithm speedup with reasoning in ZFC}
\label{sec:axioms}
In our second, more general example, asking the reasoning model for
an argument amounts to looking up an axiom in a shared table.
The axiom gives a short proof of a particular statement. JIT can
wait for the next bit to reveal which statement to prove.
This setup provides a model of a general numerical algorithm that uses proofs to make decisions in each iteration. While usually no independent axioms will be used in numerical algorithms, this models mathematical knowledge unknown or unavailable to the algorithm designer before execution.

We measure the length of the resulting proofs and disregard the
cost of the lookup. We work in
Zermelo--Fraenkel set theory with the axiom of choice (ZFC), a standard
foundation for mathematics.

For each $n\geq1$, we fix the known part $p$ of the input. It specifies
the number of rounds $n$ and the rule assigning a statement $F_{s,n}$
to each nonempty binary string $s$ of length at most $n$. The set of
instances is again
\[
  X_n=\{(p,z):z\in\{0,1\}^n\}.
\]
Here $z=(z_1,\ldots,z_n)$ specifies a path from the root to a leaf
of the binary tree. In round $k$ of Task~\ref{task:prefix} we observe the bit $z_k$ and must
prove $F_{s,n}$ for the current \emph{prefix} $s=z_1\cdots z_k$.
For example, the observations $0,1,1$ require proofs for $0$, $01$
and $011$ in turn. PRE must cover all $N=2^{n+1}-2$ nonempty
prefixes in the binary tree. JIT needs only the $n$ nonempty prefixes of $z$.

\begin{task}[H]
  \caption{Proving a statement for each observed prefix}
  \label{task:prefix}
  \begin{algorithmic}[1]
    \Require $p$ known in advance, specifying $n$ and the rule $s\mapsto F_{s,n}$
    \Ensure A proof for each nonempty prefix of $z$ by the end of the corresponding round
    \For{$k=1,\ldots,n$}
      \State Observe $z_k\in\{0,1\}$
      \State Output a proof of $F_{s,n}$ for $s=z_1\cdots z_k$
    \EndFor
  \end{algorithmic}
\end{task}

We show in Proposition~\ref{prop:axiom-choice} below that there are statements $F_{s,n}$ such that PRE requires an exponentially larger proof library than JIT.
To that end, let $B(s,r)$ assert that the program of Hamkins~\cite[Theorem~9]{HamkinsZFC}
for ZFC never halts on input $(s,r)$, encoded as a single natural number.
If ZFC is consistent, these statements are true in the usual natural
numbers but \emph{mutually independent} over ZFC, meaning that ZFC
cannot rule out any finite assignment of truth values to them.
Indeed, Theorem~9 allows us to prescribe arbitrarily on which of
finitely many inputs the program halts in a suitable model of ZFC.
We use binary notation, prefixing $s$ with a $1$ to preserve leading
zeros. Write $A_{s,r}$ for the assertion that $r<2^n$ and $B(s,r)$
holds. Then $P_{s,n}=\exists r\, A_{s,r}$ says that at least one such
$r$, called a \emph{witness}, exists.

For each $n$, draw the witnesses $r_s$ independently and uniformly
from $\{0,\ldots,2^n-1\}$. Only the selected $A_{s,r_s}$ are available
as extra axioms, i.e., premises accepted without proof. PRE and JIT
can both read this table when writing proofs. For fixed $n$, the
same table is used for every $x\in X_n$. Its $nN$ bits are part of the proof
system and do not count towards the total proof length.

A library may share proof lines and specialize general theorems.
Each extra axiom used must appear in full as a marked premise.
We allow any fixed lossless encoding with the option of storing
proofs verbatim. The decoder must recover the library or reject the
bit string in finite time without consulting the table.

\begin{proposition}
\label{prop:axiom-choice}
Assume that ZFC is consistent.
Given $p$ in advance, the algorithm receives an arbitrary
$z\in\{0,1\}^n$ one bit at a time. By the end of round $k$ it must
provide a proof of $F_{s,n}$ for the prefix $s=z_1\cdots z_k$.
For each such encoding of proof libraries, we can choose the statements
$F_{s,n}$ before drawing the numbers $r_s$ so that the following holds.
For every $n\geq1$ and every nonempty prefix $s$ of length at most $n$,
$F_{s,n}$ is provable in ZFC alone, without any extra axioms.
For every $n\geq1$ and every realization of the shared table,
$C_{\mathrm{JIT}}(n)\leq K n^2$, where $K$ depends only on the
fixed formulas, proof rules and binary encoding. On the other hand, there holds almost surely
\[
  C_{\mathrm{PRE}}(n)\geq n2^n
  \qquad\text{for all sufficiently large }n.
\]
\end{proposition}

\begin{proof}
We first construct statements $F_{s,n}$ such that any short proof of
$F_{s,n}$ requires the extra axiom $A_{s,r_s}$.
Following G\"odel~\cite{Buss,Godel}, we seek a statement
of the form $F_{s,n}=P_{s,n}\lor H_{s,n}$, where $\lor$ means
\emph{or} and $H_{s,n}$ states that
\begin{quote}
no proof library encoded in at most $4^n$ bits proves $F_{s,n}$
using only extra axioms $A_{t,r}$ with $t\ne s$ and $0\le r<2^n$.
\end{quote} 
We use G\"odel's encoding of formulas and proofs as natural numbers.
Let $q$ be the code of a formula $Q$ with free variables $s,n$.
We define $G(q,s,n)$ to express the following statement in ZFC.
\begin{quote}
No library encoded in at most $4^n$ bits proves $P_{s,n}\lor Q(s,n)$
using only extra axioms $A_{t,r}$ with $t\ne s$ and $0\le r<2^n$.
\end{quote}
There is no self-reference in $G$ since $Q$ is arbitrary. ZFC proofs
can be checked mechanically. For fixed $q,s,n$, ZFC can therefore
describe the search through all libraries encoded in at most $4^n$
bits for a proof of $P_{s,n}\lor Q(s,n)$. The
formula $G(q,s,n)$ asserts that this search fails. The cutoff $4^n$
makes the search finite. Allowing \emph{all} candidates $A_{t,r}$
from other prefixes makes it independent of the table.

Applying the diagonal lemma with parameters~\cite[Proposition~1]{Critch}
to $G$ gives a formula $H$ with free variables $s,n$.
Let $h$ be the code of $H$. Then ZFC proves
\[
  H(s,n)\ \Longleftrightarrow\ G(h,s,n).
\]
By definition of $G$, the right-hand side gives exactly the required statement.
We can now define
\[
  H_{s,n}:=H(s,n),\qquad F_{s,n}:=P_{s,n}\lor H_{s,n}.
\]
Thus $H_{s,n}$ refers to the search for a proof of $F_{s,n}$,
which itself contains $H_{s,n}$.

We next show that $F_{s,n}$ is provable in ZFC alone. Suppose the
search found a library of at most $4^n$ bits proving $F_{s,n}$
using only extra axioms from prefixes $t\ne s$.
ZFC could verify this library and thus disprove $H_{s,n}$.
Since $F_{s,n}=P_{s,n}\lor H_{s,n}$, this would prove $P_{s,n}$
from ZFC and the other axioms alone.
Yet by mutual independence it is consistent with ZFC to
accept all these other axioms and deny $B(s,r)$ for every $0\le r<2^n$,
ruling out every witness for $P_{s,n}$. Hence the search must fail.
For each fixed $s,n$, ZFC can verify this by exhaustive search up to
the cutoff $4^n$ and thus prove $H_{s,n}$ and $F_{s,n}$ without any
extra axioms. Every such proof of $F_{s,n}$ exceeds $4^n$ bits.

Using $A_{s,r_s}$, we can infer $P_{s,n}$ and then $F_{s,n}$.
Let $a$ be the number of bits in the verbatim encoding of this proof
after omitting the digits of all numerals that depend on $s$, $n$
or $r_s$. The remaining bits encode the fixed parts of the formulas,
the inference rules and the separators. Thus $a$ is independent of
$s$, $n$ and $r_s$. Let $\ell$ count the occurrences of these
numerals. Each has at most $n+1$ binary digits, so at $b$ bits per
digit the proof takes at most $a+b\ell(n+1)\leq Kn$ bits with
$K:=a+2b\ell$. JIT constructs one such proof in each of the $n$
rounds, so $C_{\mathrm{JIT}}(n)\leq Kn^2$.

We now prove the almost sure lower bound for PRE even when the
library is compressed.
Every library proving $F_{s,n}$ in at most $4^n$ bits must use
$A_{s,r_s}$. Otherwise, the search described above
would have found the library. The use of this axiom reveals the number $r_s$ directly from the proof.

The shared table contains the random number $r_s$ for each prefix, such that there are $m=nN$ random bits in the table. Since
$n\leq 2^{n-1}$, we have $m<n2^{n+1}\leq4^n$. Any PRE library
shorter than $m-n$ bits therefore falls below the cutoff. Its
axioms therefore must reveal every witness $r_s$, so its encoding
determines all $m$ bits of the table.

Randomly drawing the $r_s$ produces $2^m$ equally likely tables, of which fewer than $2^{m-n}$ admit
descriptions shorter than $m-n$ bits. Hence the probability that
$C_{\mathrm{PRE}}(n)<m-n$ for some $n\ge k$ is at most
$\sum_{n\ge k}2^{-n}=2^{1-k}\to0$ as $k\to\infty$.
Thus, almost surely, $C_{\mathrm{PRE}}(n)\geq m-n=n(2^{n+1}-3)
\geq n2^n$ for all sufficiently large $n$.
\end{proof}

\subsection{Estimating proof search time and speculative execution}
\label{sec:speculation}

Can we tell from a statement how long it will take to prove it?
If ZFC is consistent, there is no computable upper bound on the
length of a shortest ZFC proof in terms of the statement alone.
Suppose an algorithm returned a
finite bound for every statement, valid whenever a proof exists.
We could then check all bit strings up to that length and decide
whether the statement is provable, contradicting the undecidability
of ZFC~\cite{TMR}. The same argument rules out a general
time bound for a search that finds a proof whenever one exists.

Empirical estimates are possible. In the Isabelle Archive of Formal
Proofs, Blanchette et al.~\cite{BHMN} found that the relation between
statement length and proof length varies considerably across articles.
Patel et al.~\cite[Fig.~1]{Patel} trained a model to predict the
number of lines of a Lean proof from the statement, definitions and
available lemmas. On $4615$ validation examples derived from the Lean
library Mathlib, they report a Spearman rank correlation of $0.912$
between predicted and reference lengths. The model tended to
underestimate long proofs.

Proof length alone does not determine how much time a prover spends
pursuing unsuccessful arguments. K\"uhlwein and Urban~\cite{KU}
predict search time directly. Their system MaLeS learns from previous
runs to estimate the running time of each search strategy from
features of the new problem. Training only on successful runs biases
the estimates towards shorter times.

What if the solver must choose a branch before the proof is ready?
A processor can predict the outcome of a branch instruction and
start executing the predicted branch while it evaluates the
condition~\cite{SS}. In the proof assistant Coq, later proofs can
already use a lemma while its proof is being checked~\cite{BTT}.

We propose a speculative variant of Algorithm~\ref{alg:blueprint}.
A fast model first proposes a claim
and a proof sketch. The argument may contain gaps and even the claim
may be false. The solver saves its state and tentatively follows the
branch suggested by the claim. In parallel, a second model tries to
complete or repair the proof. The solver accepts results that depend
on the claim only after an independent checker has verified it for the
saved state. If verification fails or a deadline expires, the solver
discards the dependent work and resumes the original method from the
saved state.

How often must the prediction succeed for speculation to pay off?
Let $p_\tau$ be the probability that the checker accepts a proof
within $\tau$ seconds. For fixed models and a fixed checker, we can
estimate $p_\tau$ by the fraction of similar questions for which the
checker accepted a proof by the deadline, counting timeouts at $\tau$
as failures. Relative to continuing
Algorithm~\ref{alg:blueprint} without speculation, let $s$ be the mean
time saved on success and $\ell$ the mean time lost on failure, both
excluding a fixed overhead $c$ incurred on every attempt. Speculation
then saves time in expectation precisely when
\[
  p_\tau s > (1-p_\tau)\ell + c .
\]

To illustrate the proposal, consider the optimization problem of
Section~\ref{sec:optimization}. The fast model might claim that every
minimizer lies in a subset $D'$ of the search domain $D$. The optimizer
can immediately evaluate points in $D'$ and postpone those outside it.
Only a verified proof permits the optimizer to discard the postponed
points. Even if the claim is false, every function value computed in
$D'$ remains valid. In this case $\ell$ reflects the cost of a less
favorable order of evaluations.

\subsection{A proof system with predictable computational cost}
\label{sec:local-regularity}

In the preceding examples, we measured the length of the proofs
required by the algorithm. As discussed in Section~\ref{sec:speculation},
estimating the work needed to find these proofs is considerably more
difficult. We now consider a class of mathematical questions for which
we can bound this work.

Suppose we want to prove a smoothness estimate for a piecewise rational
function $f\colon D\to\mathbb R$ on an open Euclidean ball
$B_\varepsilon(x)\subset D$. We bound the relevant derivatives on each
piece that meets the ball and check agreement across interfaces.
Under the locality condition below, shrinking the ball reduces the
work bound down to a fixed overhead. This makes such estimates
particularly attractive for JIT. Once the current iterate $x$ is
known, the algorithm can restrict its question to a neighborhood of $x$.

If we know how to prove these estimates, why use JIT? Hardcoding
the proof procedure would require us to prescribe an input format
for $f$. With JIT, a reasoning model can construct a proof for the
current ball from any sufficiently precise description of $f$,
whether a formula, a piece of source code or a definition in words. Moreover, JIT can find shortcuts or improved estimates the hardcoded logic would miss.

\subsubsection{Piecewise rational functions}
In classical numerical analysis, we usually make assumptions about
the smoothness or integrability of input functions and otherwise
treat them as black boxes. To use JIT effectively, we need additional
information, such as an explicit formula on each part of the domain.

Let $D\subset\mathbb R^d$ have diameter one and let $Q_1,\ldots,Q_N$
cover $D$. The regions have disjoint interiors and each is the
closure of its interior relative to $D$. We describe each $Q_i$ by
polynomial inequalities with rational coefficients and associate
with it a rational function
\[
  f_i(y)=\frac{p_i(y)}{q_i(y)},\qquad
  p_i,q_i\in\mathbb Q[y_1,\ldots,y_d],\qquad
  q_i(y)\ne0 \quad\text{for all }y\in Q_i.
\]
We set $f(y)=f_i(y)$ whenever $Q_i$ is the only region containing
$y$. On a shared boundary we use a prescribed choice among the
incident formulas.

Such functions need not be bounded on $D$. A denominator can
approach zero at a boundary point outside $D$. For instance,
$f(y)=1/y$ on $D=(0,1)$ has a singularity at $0$. Inside $D$,
the function or its derivatives may jump across interfaces.

To find the pieces near $x$, we assume that each $Q_i$ comes with
the indices of all its neighbors. Two distinct regions are neighbors
if they intersect, even at a single point.
Given $i$, we can access the inequalities defining $Q_i$, the
coefficients of $p_i$ and $q_i$, and the neighbor list directly.
We fix $d$ and impose uniform bounds on all polynomial degrees,
the number of inequalities per region and the number of neighbors
per region.

\begin{definition}\label{def:locality}
A family of such partitions satisfies the \emph{locality condition}
with exponent $b>0$ if there is a constant $A>0$ such that
\[
  \#\{i:Q_i\cap B_\varepsilon(x)\ne\varnothing\}
  \leq A(1+N\varepsilon^b)
\]
for every partition in the family and every ball
$B_\varepsilon(x)\subset D$. The constants $A$ and $b$ are
independent of $N$, $x$ and $\varepsilon$.
\end{definition}

The exponent $b$ need not be an integer. It describes how the
regions are distributed over the domain. Halving the trial radius
reduces the term $N\varepsilon^b$ by a factor of $2^b$.

Classical $hp$-finite element functions on a given simplicial mesh
belong to this class when the vertices and the coefficients of the
local polynomials are rational. Each element $Q_i$ is described by
linear inequalities and $q_i\equiv1$. The polynomial degree may vary
from element to element. The constants in the work estimate below
depend on the largest local degree.

For a shape-regular, quasi-uniform family of such meshes on a fixed
domain, the locality condition holds with $b=d$. Indeed, if $h$ is
the largest element diameter, each element meeting $B_\varepsilon(x)$
lies in $B_{\varepsilon+h}(x)$ and has volume comparable to
$h^d\simeq N^{-1}$. Comparing volumes gives the asserted bound. Also for many families of adaptively refined meshes with local quasi-uniformity, the locality condition holds with $b=d$ as long as $\varepsilon\simeq h_x$, where $h_x$ denotes the maximum local element diameter.

\subsubsection{Cost of proving local smoothness}
\label{sec:certifying-smoothness}
We assign unit cost to exact arithmetic operations, indexed memory
accesses and comparisons of real algebraic numbers of bounded degree
(real roots of nonzero polynomials of bounded degree with integer
coefficients).

Let $B=B_\varepsilon(x)\subset D$. For $k=0,1,2,\ldots$, let
$C^k(B)$ denote the space of functions with continuous partial
derivatives through order $k$ on $B$. We define the Lipschitz
constant and the $C^k$ norm by
\[
  \operatorname{Lip}_B(f)
   =\sup_{\substack{y,z\in B\\y\ne z}}
        \frac{|f(y)-f(z)|}{\|y-z\|_2},
  \qquad
  \|f\|_{C^k(B)}
   =\max_{|\alpha|\leq k}\sup_{y\in B}|\partial^\alpha f(y)|.
\]
Here $|\alpha|$ is the total order of the partial derivative.
We set $\|f\|_{C^k(B)}=+\infty$ if
$f\notin C^k(B)$. The full Lipschitz norm is
$\max\{\|f\|_{C^0(B)},\operatorname{Lip}_B(f)\}$.

\begin{lemma}\label{lem:local-norms}
Let $f$ be piecewise rational as above on a partition into $N$
regions from a family satisfying Definition~\ref{def:locality}
with exponent $b$.
Fix an integer $k\geq0$ and let $B=B_\varepsilon(x)\subset D$ with
$x\in\mathbb Q^d$ and $\varepsilon\in\mathbb Q_{>0}$. Given the
region identified when evaluating $f(x)$, we can compute
$\|f\|_{C^k(B)}$, $\operatorname{Lip}_B(f)$ and the
full Lipschitz norm on $B$ exactly in $O(1+N\varepsilon^b)$ additional
operations. Each result is either a real algebraic number of bounded
degree or $+\infty$.
\end{lemma}

\begin{proof}
Starting with the region selected
at $x$, we mark each region we visit and recursively visit its
unmarked neighbors that meet $B$. If the search missed any region
meeting $B$, the visited and missed regions would split $B$ into
two disjoint nonempty relatively closed sets, contradicting its
connectedness. 

A piecewise $C^k$ function on a finite closed cover of $B$ is
globally $C^k$ on $B$ if the pieces and all their partial derivatives
through order $k$ agree on common boundaries. Here each rational
formula $f_i$ is smooth on a neighborhood of $Q_i\cap B$ because
$q_i$ does not vanish on $Q_i$. Thus it suffices to check
for every pair of neighboring regions that
\[
  \partial^\alpha f_i(y)=\partial^\alpha f_j(y)
  \qquad\text{for all }y\in Q_i\cap Q_j\cap B
  \text{ and }|\alpha|\leq k.
\]
If the test succeeds, we obtain
\[
  \|f\|_{C^k(B)}
  =\max_{i:Q_i\cap B\ne\varnothing}\ \max_{|\alpha|\le k}
     \ \sup_{y\in Q_i\cap B}|\partial^\alpha f_i(y)|.
\]

For the Lipschitz constant, we compare only the function values
across interfaces. A mismatch gives a discontinuity and hence
$\operatorname{Lip}_B(f)=+\infty$.
If the values agree, the smallest Lipschitz constant is
\[
  \operatorname{Lip}_B(f)
  =\max_{i:Q_i\cap B\ne\varnothing}
     \ \sup_{y\in Q_i\cap B}\|\nabla f_i(y)\|_2 .
\]
Indeed, the polynomial inequalities divide any line segment in $B$
into finitely many pieces on each of which the mean value theorem
applies. Conversely, directional derivatives in the interiors give
the lower bound. Taking the maximum of $\operatorname{Lip}_B(f)$
and the order-zero norm gives the full Lipschitz norm.

To compute the supremum of $g=|\partial^\alpha f_i|$ on a nonempty
intersection $Q_i\cap B$, we seek the smallest upper bound $t\geq0$.
Write $\partial^\alpha f_i=p/q$ with polynomials $p,q$ over
$\mathbb Q$. Since $q(y)^2>0$ on $Q_i$, we can square both sides of
$g(y)\leq t$ and clear the denominator to obtain the equivalent
inequality $p(y)^2\leq t^2q(y)^2$. Thus $t$ fails to be an upper
bound precisely when some $y\in\mathbb R^d$ satisfies
\[
  y\in Q_i,\qquad
  \sum_{j=1}^d(y_j-x_j)^2<\varepsilon^2,\qquad
  p(y)^2-t^2q(y)^2>0.
\]
All these conditions are polynomial inequalities in $(y,t)$ with
rational coefficients. Projecting the set of such pairs with
$t\geq0$ onto the $t$-axis gives exactly the values of $t$ for
which a violation exists. Real quantifier
elimination~\cite[Theorems~2.1 and~2.27]{Basu} computes this
projection as a finite union of sets, each described by polynomial
inequalities in $t$ alone.

For example, consider $g(y)=|y_1+y_2|$ on the open disk
$y_1^2+y_2^2<\varepsilon^2$. In the coordinates $s=y_1+y_2$ and
$z=y_1-y_2$, a violation means that $t^2<s^2$ and
$s^2+z^2<2\varepsilon^2$. For fixed $s$, the minimum of $s^2+z^2$
over $z$ is $s^2$. Eliminating $z$ therefore leaves the question
whether some $s$ satisfies
$t^2<s^2<2\varepsilon^2$. Such an $s$ exists exactly when
$t^2<2\varepsilon^2$. Hence the bound holds throughout the disk
if and only if $t^2\geq2\varepsilon^2$ for $t\geq0$. The supremum
$\sqrt{2}\,\varepsilon$ is never attained.

In general, the set of nonnegative upper bounds is either empty
or an interval $[M,\infty)$, where $M$ is the supremum. The signs of the
nonzero output polynomials can change only at their real roots.
Thus it suffices to test $0$ and the positive roots in increasing
order. The first valid bound is $M$. We can specify each root
exactly by its polynomial and its index among the real roots.
If no candidate works, the supremum is $+\infty$. The same procedure
applies to the gradient norm after squaring and clearing denominators.
Quantifier elimination also decides intersection tests and agreement
on interfaces.

For fixed $d$ and $k$, the quotient rule gives uniform degree bounds
for the numerators and denominators of all derivatives through order
$k$. Hence the number and degrees of the polynomials in each
quantifier elimination problem are bounded independently of $N$.
Each finite endpoint therefore has bounded algebraic degree.
Since each visited region requires only a bounded number of
derivative and neighbor tests, the work per visited region is $O(1)$.
By Definition~\ref{def:locality}, at most $A(1+N\varepsilon^b)$
regions meet $B$, which proves the work bound.
\end{proof}

For $\varepsilon\geq N^{-1/b}$, certifying local smoothness therefore
costs an $O(\varepsilon^b)$ fraction of a scan of all $N$ formulas.
For $\varepsilon\leq N^{-1/b}$, we have $N\varepsilon^b\leq1$, so
the ball meets at most $2A$ regions. The total overhead after
evaluating $f(x)$ is then $O(1)$. The cost in bits also depends on
the lengths of the input numbers.

\section*{Examples of deductive numerics}

The next four sections illustrate how a proof based on intermediate
results can guide a numerical algorithm. We use such proofs to choose
the length of a Newton step (Section~\ref{sec:newton-step}),
guide mesh refinement by sharpening an error bound (Section~\ref{sec:afem}),
exclude regions that contain no minimizer (Section~\ref{sec:optimization})
and certify when the forced heat equation can replace the
Navier--Stokes equations within a prescribed tolerance
(Section~\ref{sec:flow}).

\section{Optimal step lengths in Newton's method}
\label{sec:newton-step}
Consider Newton's method for minimizing $f\colon D\to\mathbb R$.
Along the Newton direction, the linear approximation predicts a decrease proportional
to the step length. The key question is how much of this decrease can we guarantee
from the local curvature, and how much work should we spend on
the proof?

Suppose $\nabla f(x)\ne0$ and $\nabla^2 f(x)$ is positive definite.
Write
\[
  p=-[\nabla^2 f(x)]^{-1}\nabla f(x),\qquad
  v=\frac{p}{\|p\|_2},\qquad a=-\nabla f(x)\cdot v>0 .
\]
Choose $0<R\leq\|p\|_2$ such that $\overline{B_R(x)}\subset D$
and $f$ is $C^2$ on a neighborhood of this closed ball. The next Newton
iterate is given by $x+rv$ for some $0<r\leq R$, with $r=\|p\|_2$ giving
the full Newton step. For each trial radius $r$, define
\[
  M(r)=\|\partial_v^2 f\|_{C^0(B_r(x))}
      =\sup_{y\in B_r(x)}|v^\top\nabla^2 f(y)v|.
\]
Taylor's estimate bounds the decrease before we evaluate
$f$ at the trial point,
\begin{equation}\label{eq:newton-decrease}
  f(x)-f(x+rv)\geq ar-\tfrac12 r^2 M(r)=:\Delta(r).
\end{equation}
We call $r$ admissible if $rM(r)\leq a$. This guarantees at least
half the decrease $ar$ predicted by the linear approximation.

For a piecewise rational function on a partition $Q_1,\ldots,Q_N$
as in Section~\ref{sec:local-regularity}, we can decide admissibility
without computing or approximating $M(r)$. Indeed, $rM(r)\leq a$
holds if and only if every region
$Q_i$ meeting $B_r(x)$ satisfies
\begin{equation}\label{eq:newton-admissibility}
  r\,|\partial_v^2 f_i(y)|\leq a
  \qquad\text{for all }y\in Q_i\cap B_r(x).
\end{equation}
As in the proof of Lemma~\ref{lem:local-norms}, real quantifier
elimination decides this inequality directly, even when the
supremum is irrational. Alternatively, a certified upper
bound $U(r)\geq M(r)$ suffices to accept a step if $rU(r)\leq a$.
If this test fails, the step may still be admissible.

For a partition with locality exponent $b$, Lemma~\ref{lem:local-norms}
motivates the work model $W(r)=w+cNr^b$ per step.
Here $w>0$ includes the cost of computing the
Newton direction and the fixed cost of an admissibility test. The term
$cNr^b$ with $c>0$ accounts for the work of inspecting the
additional regions as the trial radius grows.

\begin{proposition}\label{prop:newton-step}
Among admissible step lengths, the guaranteed decrease per unit
of modeled work, $\frac{ar/2}{W(r)}$, is maximized by
\[
  \widehat r=\max\{0<r\leq\rho:rM(r)\leq a\},\qquad
  \rho=
  \begin{cases}
    R, & 0<b\leq1,\\[2pt]
    \min\bigl\{R,\bigl(w/((b-1)cN)\bigr)^{1/b}\bigr\}, & b>1 .
  \end{cases}
\]
Even with non-admissible step lengths, the Taylor estimate~\eqref{eq:newton-decrease}
can improve this guarantee by at most a factor of two,
\[
   \frac{a\widehat r/2}{W(\widehat r)}
   \geq \frac12\max_{0<r\leq R}\frac{\Delta(r)}{W(r)} .
\]
\end{proposition}

\begin{proof}
Continuity of the directional second derivative on the closed
ball implies continuity of $M$. As $M$ is nondecreasing, the
admissible radii form an interval $(0,r_*]$. The derivative of $r/W(r)$ has
the sign of $w-(b-1)cNr^b$. Hence the ratio increases up to $\rho$
and decreases thereafter, proving the first assertion.

For an admissible $r$, the estimate $\Delta(r)\leq ar$ gives the
second assertion by optimality of $\widehat r$. If $r$ is inadmissible
and $\Delta(r)>0$, then $a<rM(r)<2a$. Thus $r/2$ is admissible and
$\Delta(r)<ar/2$. Consequently,
\[
   \frac{\Delta(r)}{W(r)}
   \leq \frac{ar/2}{W(r/2)}
   \leq 2\,\frac{a\widehat r/2}{W(\widehat r)} .
   \qedhere
\]
\end{proof}

For $b\leq1$ the method takes the longest admissible step. For
$b>1$ it can pay to stop earlier. If the cost of certification
limits the step, then $cN\widehat r^b=w/(b-1)$. Thus a more
expensive Newton solve justifies spending more work on a proof
that allows a longer step.

A related question arises in numerical continuation. Kearfott and
Xing~\cite{KX} sought the longest predictor step for which they could
verify by interval arithmetic that the corrector would converge to
a point on the same solution branch.

\emph{Finding the step length.}
Testing the full Newton step first may require inspecting many
regions that play no role in the accepted step. We therefore
start at $\min\{N^{-1/b},\rho\}$. Whenever $rM(r)\leq a$ and
$r<\rho$, we increase the trial radius to $\min\{2r,\rho\}$.
If the test fails, the regions already visited
suffice to find $\widehat r$ exactly. We replace $r$ in
\eqref{eq:newton-admissibility} by a variable $t$ and eliminate
$y$ to find the largest $t\in(0,r]$ allowed by each region.
The minimum of these values is $\widehat r$. Its admissibility
already guarantees a decrease of at least $a\widehat r/2$.

Proposition~\ref{prop:newton-step} holds for any real $b>0$. For
an exact implementation in the arithmetic model of
Section~\ref{sec:certifying-smoothness}, take $b$
fixed and rational, with rational data and $R$ either rational or
equal to $\|p\|_2$. Then all trial radii and thresholds have
bounded algebraic degree.
Testing the first radius costs $O(1)$. Thereafter $Nr^b$ grows geometrically
until the final trial, whose radius is at most $2\widehat r$.
Thus the entire search costs $O(1+N\widehat r^b)$, the same work
bound as testing the chosen step length alone.

\emph{Numerical example.}
We demonstrate that JIT can recover quadratic convergence of a Newton method even when sophisticated line-search algorithms converge only linearly until they are very close to the minimum. While the example is constructed, it serves as a prototypical example of a convex and smooth function that is perturbed by small oscillations. 

We construct an (almost) uniform partition of $(0,1/10)$ with nodes $a_1=h\in(0,1/10)$ and $a_{j+1}=a_j+h_j$ with
$0.9h\leq h_j\leq1.1h$ as long as $a_m\leq1/10$. Note that the slight deviations from uniformity are only used to demonstrate that the example does not depend on precise parameter choices.
For $1/4\leq\lambda\leq3/8$, define
$f\colon \mathbb{R}\to \mathbb{R}$ by
\begin{align*}
  f(0)&=f'(0)=0,\\
  f''(x)&=1+\sum_{j=1}^{m-1} T_\lambda\left(\frac{|x|-(a_j+a_{j+1})/2}{h_j}\right),\\
  T_\lambda(s)&=\frac{\max\{0,\lambda-|s|\}}{\lambda^2}.
\end{align*}
On each interval $[a_j,a_{j+1}]$ and $[-a_{j+1},-a_j]$, $f''-1$ is
a triangular peak of area $h_j$. In particular, $1\leq f''\leq5$
independently of $h$.

We choose $w=64$ to model situations in which computing the Newton direction costs as much as
several dozen function evaluations as, e.g., high-dimensional problems, PDE-constrained optimization (requires adjoint problem solves)
, or nonlinear problems.

\emph{JIT reasoning.}
The $N=6(m-1)+1$ polynomial pieces of $f$ satisfy the locality condition from Definition~\ref{def:locality}
with $b=1$. We count one additional evaluation
of $f$ or the inspection of one polynomial piece as one unit of work.
With $w=64$ and $c=1$, the modeled JIT reasoning cost of a step of length $r$ is
$64+Nr$. This cost excludes the time spent waiting for the model's reply.

At each iterate we open a fresh Codex session and ask the reasoning
model for the longest admissible step and a proof of its maximality.
The question stays the same. Only the data we send with it vary,
namely the formula for $f$ and the values of $x$, $f'(x)$ and $f''(x)$.
We give $f$ as a sum of truncated cubic powers and leave the
derivation of the curvature bounds to Codex.

Codex returns a radius $r$ and an upper bound $U$ on $|f''|$ throughout
$[x-r,x+r]$ such that $rU\leq |f'(x)|$. We take the full Newton step
if admissible. Otherwise, we ask for $r$ rounded down to a multiple of
$2^{-56}$ and a point $y$ with
$|y-x|\leq s$, $s|f''(y)|>|f'(x)|$, $s=\min\{r+2^{-56},R\}$.

In this example, Codex derives a global curvature bound and identifies a peak in the proposed interval that attains it.
At $x_{10}\approx0.941h$, the interval for the longest admissible step
contains no peak. Codex shows that $f''$ attains its maximum of about
$2.435$ at the right endpoint. This local bound increases the
step length from about $0.257h$ to $0.386h$, a gain of $51\%$.
Finally, Codex shows that $2x_{11}<9h/8$, where $9h/8$ is the start
of the first peak. Thus $f''=1$ throughout $[0,2x_{11}]$ and the
full Newton step reaches zero.

For comparison with PRE, we use
Armijo backtracking~\cite[Algorithm~3.1]{NocedalWright}, which
tries $t=1,1/2,1/4,\ldots$ until
\[
  f(x+tp)\leq f(x)+\sigma t f'(x)p .
\]
We model the cost of a step with $j$ rejections as $64+j$ independently of the step size. Both methods stop when
$|f'(x)|\leq10^{-10}$. For $n=4,\ldots,11$ we set $h=\alpha 2^{-n}$
and test the same $120$ parameter combinations in the ranges
\[
  x_0,\alpha\in[0.1,0.2],\qquad
  \lambda\in[1/4,3/8],\qquad
  \sigma\in[10^{-5},2\cdot10^{-4}].
\]
A common Armijo parameter choice is $\sigma=10^{-4}$~\cite[Section~3.1]{NocedalWright}.
To demonstrate independence of precise parameter choices, we use equally spaced knots $a_j=jh$ for all $16$ combinations of parameter endpoints. In the remaining $104$ runs, we sample the
parameters and the relative knot spacings $h_j/h$ independently
and uniformly over their respective ranges.

\begin{figure}
\centering
\includegraphics[width=0.93\linewidth]{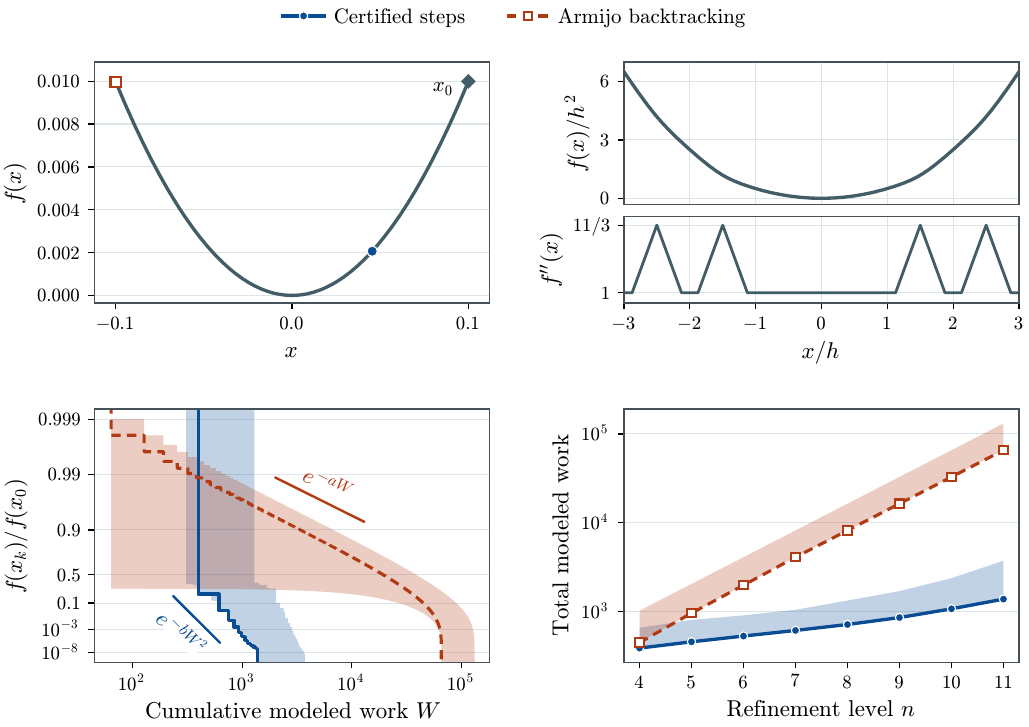}
\caption{Above, $f$ with the first iterates and a close-up with $f''$.
Below, the relative objective $r=f(x_k)/f(x_0)$ at $n=11$ on the
$-\log(-\log r)$ scale and total work.
The empirical rates illustrate an exponential separation between
Armijo (PRE) and certified steps (JIT) at equal work $W$.
Curves show the run of least work per method and level.
Shading spans all $120$ runs.}
\label{fig:newton}
\end{figure}

The objective and convergence curves in Figure~\ref{fig:newton}
use the same uniform grid at $n=11$ with $x_0=0.1=1024h$ and
$\lambda=3/8$. Even in the close-up, $f$ looks almost quadratic.
Yet between successive positive grid points, $f''$ rises from $1$
to $11/3$ and returns to $1$.

\emph{Armijo backtracking leads to repeated overshooting.}
With $\sigma=10^{-5}$, Armijo accepts every full step and produces
the iterates
\[
  (x_k/h)_{k=0}^{1024}=(1024,-1023,1022,-1021,\ldots,2,-1,0).
\]
At \emph{each} of the $1023$ crossings, half the step would have
placed the iterate at $\pm h/2$, just one Newton step from the
minimizer. We checked that in all $960$ runs every full step
passes the Armijo test even at $\sigma=2\cdot10^{-4}$. Thus the
Armijo iterates are independent of $\sigma$ in the tested range.

The overshooting persists on perturbed grids because a full Newton
step maps an entire neighborhood of each grid point to a single
point. Indeed, each triangular peak leaves a margin of width
$(1/2-\lambda)h_j\geq 0.1125h$ at either end of its cell. Hence,
for $|x-a_j|\leq 0.1h$,
\[
  f''(x)=1,\qquad f'(x)=x+a_j-h,\qquad
  x-\frac{f'(x)}{f''(x)}=h-a_j.
\]
For $j\geq2$, this point lies within $0.1h$ of $-a_{j-1}$ since
$|(h-a_j)+a_{j-1}|=|h-h_{j-1}|\leq0.1h$. The same argument applies
by symmetry for $x<0$. Since $f''=1$ beyond $a_m$, every starting
point $x_0\in[0.1,0.2]$ gives the same first trial point $h-a_m$.
Thus, if Armijo accepts every full step, the iterates cross zero
$m-1$ times and reach $h-a_1=0$ on step $m$.

This overshooting increases with $n$. At $n=11$, Armijo takes $1024$ to $2051$ steps
and the JIT method takes $12$ to $20$. The ratio of Armijo
work to certified work ranges from about $28$ to $64$ across the
$120$ paired runs.

Note that
a stricter Armijo test can prevent repeated overshooting.
With $\sigma=0.1$, Armijo takes only $2$ to $8$ steps. However, given $\sigma$, it is straightforward to modify the example such that Armijo backtracking is suboptimal.

We also mention that the function is, in principle, sufficiently smooth for local quadratic convergence of Newton's method to apply. Since $f''\geq1$, the standard
estimate for a full Newton step reads
\[
  |x_{k+1}|\leq \frac{L_h}{2}|x_k|^2,\qquad
  L_h=\operatorname{Lip}(f'')=\max_j\frac{1}{\lambda^2 h_j}
  \simeq h^{-1}.
\]
This estimate guarantees quadratic convergence for $|x_k|\leq 1/L_h$.
As we refine the grid, this radius shrinks proportionally to $h$ while
the initial distance from the minimizer stays fixed. In fact, a single
full Newton step reaches zero from anywhere in $[-h,h]$, where
$f(x)=x^2/2$. The advantage of JIT here lies in reaching this interval
quickly.

\section{Adaptive finite elements for a reaction--diffusion problem}
\label{sec:afem}

We return to the question in the introduction. Can we prove a sharper
error bound for the finite element solution already at hand? Consider a
plate on which the cooling rate varies rapidly in space. The residual
of a coarse approximation inherits these oscillations. Its $L^2$-norm
can be large even when contributions of opposite sign nearly cancel
in the weak formulation. We investigate how a reasoning model can
recover this cancellation in the error estimate and thereby change
both where we refine the mesh and when we stop.

\subsection{An L-shaped plate}
\begin{figure}
\centering
\begin{tikzpicture}
\begin{scope}[x=1.95cm,y=1.95cm]
  \fill[dnPale!38] (-1,0)--(0,0)--(0,-1)--(1,-1)--(1,1)--(-1,1)--cycle;
  \foreach \s in {0.1,0.2,...,0.9}{
    \draw[dnSteel,line width=.55pt] (\s,-1)--(\s,0)--(0,\s)--(-1,\s);
    \draw[dnSteel,line width=.55pt] (\s,1)--(1,\s);
  }
  \draw[dnSteel,line width=.55pt] (1,0)--(0,1);
  \draw[dnFrame,dashed] (0,1)--(0,0)--(1,0);
  \draw[dnFrame,line width=.85pt] (-1,0)--(0,0)--(0,-1)--(1,-1)--(1,1)--(-1,1)--cycle;
  \foreach \x/\y/\i in {0.5/-0.76/1,0.50/0.24/2,-0.5/0.24/3}{
    \node[fill=white,inner sep=1.5pt] at (\x,\y) {$Q_{\i}$};
  }
  \draw[dnBlue,-stealth,line width=1.9pt] (.22,-.44)--++(.56,.182);
  \draw[dnBlue,-stealth,line width=1.9pt] (.31,.56)--++(.378,.182);
  \draw[dnBlue,-stealth,line width=1.9pt] (-.69,.36)--++(.378,.56);
\end{scope}
\begin{loglogaxis}[dn axis,name=afemfull,
  at={(3.48cm,-1.95cm)},anchor=south west,
  width=.305\linewidth,height=3.9cm,xmin=100,xmax=5500000,
  ymin=.32,ymax=95,xtick={100,1000,10000,100000,1000000},
  ytick={.5,1,2,5,10,20,50},yticklabels={$0.5$,$1$,$2$,$5$,$10$,$20$,$50$},
  xlabel={Free degrees of freedom},ylabel={Relative bound (\%)},
  legend style={at={(.91,1.04)},anchor=south,font=\small,draw=none}]
 \addplot[dn baseline] table[x=unknowns,y=percent,col sep=comma]{figures/conventional-curve.csv};
 \addlegendentry{Conventional}
 \addplot[dn wait,mark size=3.5pt] table[x=unknowns,y=percent,col sep=comma]{figures/layer-curve.csv};
 \addlegendentry{Layers}
 \addplot[dn jit,mark size=1.55pt] table[x=unknowns,y=percent,col sep=comma]{figures/split-curve.csv};
 \addlegendentry{Split}
\end{loglogaxis}
\begin{axis}[dn axis,at={(afemfull.south east)},anchor=south west,
  xshift=1.15cm,width=.235\linewidth,height=3.9cm,
  xmin=28000,xmax=130000,ymin=.43,ymax=.635,restrict y to domain=0:1,
  xtick={30000,60000,90000,120000},xticklabels={$30$,$60$,$90$,$120$},
  scaled x ticks=false,ytick={.45,.5,.55,.6},yticklabels={$0.45$,$0.50$,$0.55$,$0.60$},
  xlabel={Free DOFs ($10^3$)}]
 \addplot[dnFrame,dashed,thick,mark=none] coordinates {(28000,.5) (130000,.5)};
 \addplot[dn wait,mark size=3.5pt] table[x=unknowns,y=percent,col sep=comma]{figures/layer-curve.csv};
 \addplot[dn jit] table[x=unknowns,y=percent,col sep=comma]{figures/split-curve.csv};
\end{axis}
\end{tikzpicture}
\caption{Left, the oscillation direction of the coefficient $c$ (each line indicates 50 oscillations) and the
directions proposed in the first reply~\eqref{eq:afem-directions}.
Center, relative energy-error bounds for conventional refinement
and the two proposed fluxes. The vertical drop
at $378$ degrees of freedom occurs on an unchanged mesh just by improving the error estimate.
Right, a close-up near the stopping tolerance of $0.5\%$.}
\label{fig:afem}
\end{figure}
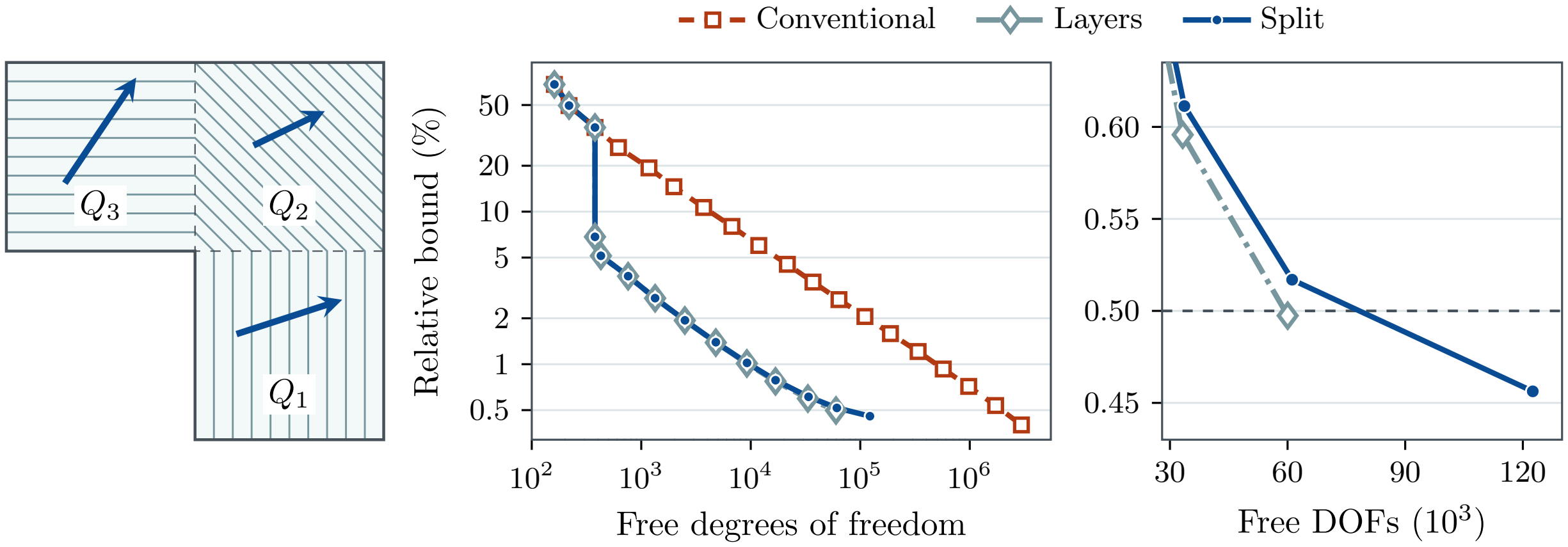

On $\Omega=(-1,1)^2\setminus[-1,0]^2$ we solve
\[
  -\Delta u+c u=f\quad\text{in }\Omega,\qquad
  u=0\quad\text{on }\partial\Omega,\qquad
  c=400+320\cos(\omega\phi),\qquad \omega=2\pi N.
\]
We take $N=500$ and $\phi(x,y)=\max\{x,0\}+\max\{y,0\}$. As we
pass from the lower right unit square $Q_1$ through the upper right
square $Q_2$ to the upper left square $Q_3$, the direction of oscillation
changes twice (Figure~\ref{fig:afem}). The heat source $f$ is the
continuous piecewise affine interpolant on the initial mesh of
\[
  400\left(
  \exp\left(-\frac{(x-0.5)^2+(y+0.125)^2}{0.105}\right)
  +0.6\exp\left(-\frac{(x+0.25)^2+(y-0.5)^2}{0.075}\right)
  \right).
\]
We divide each $Q_j$ into $8\times8$ congruent squares and split each
along its southwest--northeast diagonal. We keep $f$ fixed throughout.

On each triangulation $\mathcal T_h$ we compute the continuous
piecewise affine Galerkin solution $u_h$ with a sparse direct solver.
Since $\phi$ is affine on each triangle, we integrate the products of
polynomials and trigonometric functions analytically, even on triangles
that span many periods.

\subsection{Adaptive mesh refinement with equilibrated flux estimator}
Let $A_c(v,w):=(\nabla v,\nabla w)+(cv,w)$, $\ell(w):=(f,w)$ and
$\|w\|_c^2:=A_c(w,w)$, where $(\cdot,\cdot)$ denotes the $L^2(\Omega)$
inner product. Following the idea of equilibrated flux estimates
for reaction--diffusion problems~\cite{SmearsVohralik}, we introduce
a flux $p\in H(\operatorname{div},\Omega)$, i.e., a square-integrable
vector field with square-integrable divergence. Integration by parts
gives, for all $w\in H^1_0(\Omega)$,
\[
  A_c(u-u_h,w)=\ell(w)-A_c(u_h,w)=(p-\nabla u_h,\nabla w)+(r,w),\qquad
  r=f-cu_h+\operatorname{div}p.
\]
We are free to choose $p$. We want it to approximate $\nabla u_h$
while keeping the residual $r$ small.

Write $\|\cdot\|_T$ for the $L^2(T)$-norm on a triangle $T$ of
diameter $h_T$, let $m_T$ be the mean of $r$ on $T$ and set
$B_T=\|p-\nabla u_h\|_T$. We use the bound
\begin{equation}\label{eq:afem-bound}
 \|u-u_h\|_c^2\leq\eta^2:=\sum_{T\in\mathcal T_h}\eta_T^2,\qquad
 \eta_T^2=\min\left\{
 B_T^2+\frac{\|r\|_T^2}{80},\
 \left(B_T+\frac{h_T}{\pi}\|r-m_T\|_T\right)^2
 +\frac{|T|m_T^2}{80}\right\}.
\end{equation}
To see this, bound the contribution of each triangle to $A_c(u-u_h,w)$
by $\eta_T$ times the energy norm of $w$ on $T$.
Cauchy--Schwarz and $c\geq80$ give the first choice for $\eta_T^2$.
For the second, write $(r,w)_T=(r-m_T,w-\overline w_T)_T+(m_T,w)_T$,
where $\overline w_T$ is the mean of $w$ on $T$. Apply the
Poincar\'e inequality on convex domains~\cite{PayneWeinberger},
$\|w-\overline w_T\|_T\leq(h_T/\pi)\|\nabla w\|_T$, to the first
term and use $c\geq80$ for the second. Taking the better bound on
each triangle, summing and testing with $w=u-u_h$ proves
\eqref{eq:afem-bound}.

\emph{The adaptive loop.}
We use the standard loop
\textsc{solve} $\to$ \textsc{estimate} $\to$ \textsc{mark} $\to$
\textsc{refine}~\cite{CFPP,CKNS,Stevenson}.
Since Galerkin orthogonality gives $\|u_h\|_c\leq\|u\|_c$, we stop
when $\eta/\|u_h\|_c$ is at most the prescribed relative tolerance.
Otherwise, we use D\"orfler
marking~\cite{Doerfler} with $\theta=0.5$, i.e., we find a set $\mathcal M_h$ of
minimal cardinality such that
\[
\sum_{T\in\mathcal M_h}\eta_T^2\geq\theta\eta^2.
\]
We refine the marked triangles and any additional triangles needed
for conformity, then repeat the loop.

\subsection{How can JIT improve the error estimator?}
The conventional method uses vertex-patch equilibration~\cite[Section~2.2]{BraessSchoeberl}
with load $f-cu_h$. The
lowest-order Raviart--Thomas flux $p_h$ balances the mean residual
on each triangle, but its constant divergence cannot cancel the
oscillations of $-320u_h\cos(\omega\phi)$ within $T$.

\emph{The question to the reasoning model.}
After two refinements, the mesh has $819$ triangles and $378$ free
degrees of freedom. We give Codex the problem data, the
bound~\eqref{eq:afem-bound}, its current value, nodal samples of $u_h$
and the integrals of $u_h^2$, $(\partial_xu_h)^2$,
$\partial_xu_h\,\partial_yu_h$ and $(\partial_yu_h)^2$ over each $Q_j$.
We ask for the two components of a flux $p$, its divergence and an
explanation of why it should improve the bound without another global
solve. We allow piecewise expressions and provide the optional
symbols \texttt{px} and \texttt{py} for the two components of a
lowest-order Raviart--Thomas field $p_h$. We mention that the solver
can locally equilibrate the total flux. We leave the form of the flux
and the argument for choosing it open.

\emph{A common idea.}
We asked the reasoning model the same question with the same data
in three independent runs. All three replies proposed a flux of the form
\[
  p=p_h+u_h F,\qquad
  \operatorname{div}F=320\cos(\omega\phi).
\]
Each reply gave an explicit formula for $q=u_h F$ and instructed
the solver to determine the degrees of freedom of $p_h$ by
\emph{local equilibration of the total flux} $p_h+q$.
For each proposed $q$, the solver repeats the vertex-patch
equilibration with target gradient
$\nabla u_h-q$ and load $f-cu_h+\operatorname{div}q$. Thus $p_h$
generally differs from the conventional flux, which corresponds to $q=0$.
For $p=p_h+q$, the product rule gives
\[
  r=f-400u_h+\operatorname{div}p_h+F\cdot\nabla u_h.
\]
In each reply, both the correction $u_h F$ to the flux and the
remaining oscillatory term $F\cdot\nabla u_h$ carry a small factor
$1/\omega$. The difficulty is that the
direction of oscillation changes across the two interfaces. We must
match the normal components of $F$ there to avoid an interface
contribution to the divergence.

\emph{The first reply (split flux).}
The model split the oscillation in $Q_2$ between the two components
of the flux. It proposed
\begin{equation}\label{eq:afem-directions}
 F|_{Q_j}=\frac{320}{\omega}\sin(\omega\phi)d_j,\qquad
 d_1=(1,0.325),\quad d_2=(0.675,0.325),\quad
 d_3=(0.675,1).
\end{equation}
Since $\nabla\phi$ equals $(1,0)$, $(1,1)$ and $(0,1)$ on the three
squares, respectively, each $d_j$ satisfies $d_j\cdot\nabla\phi=1$.
This gives the desired divergence. The second components agree
across $y=0$ and the first components agree across $x=0$, so the
normal traces match.

How did the model choose the split? It used the computed weights
$w_j=\int_{Q_j}u_h^2$ to keep the size of the correction small.
Indeed,
\[
  \|u_h F\|_{L^2(\Omega)}^2
  \leq \left(\frac{320}{\omega}\right)^2\sum_{j=1}^3 w_j |d_j|^2,
  \qquad (w_1,w_2,w_3)\simeq(0.1091,0.0360,0.0339).
\]
The transverse component contributes more than three times as much
to this bound in $Q_1$ as in $Q_3$ for the same amplitude. This
explains why the model chose the smaller component, $0.325$, in $Q_1$.

\emph{The second and third replies (layer flux).}
Why carry the second component of $d_1$ throughout $Q_1$ when we
need it only on $y=0$? In both runs the reasoning model proposed
matching the normal components in thin layers. In $Q_2$ the model split
the oscillation equally between the two components,
\[
  F(x,y)=\frac{160}{\omega}\sin(\omega(x+y))
  \begin{pmatrix}1\\1\end{pmatrix}.
\]
In $Q_1$ it proposed
\[
  F(x,y)=\frac{160}{\omega}
  \left[
    \begin{pmatrix}2\sin(\omega x)\\0\end{pmatrix}
    +e^{\omega y}\begin{pmatrix}\cos(\omega x)\\\sin(\omega x)\end{pmatrix}
  \right].
\]
The first term alone has divergence $320\cos(\omega x)$.
The second term is divergence-free since
\[
  \partial_x\big(e^{\omega y}\cos(\omega x)\big)
  =-\omega e^{\omega y}\sin(\omega x)
  =-\partial_y\big(e^{\omega y}\sin(\omega x)\big).
\]
At $y=0$ it supplies precisely the missing normal component
$(160/\omega)\sin(\omega x)$ and decays exponentially into $Q_1$
on the length scale $1/\omega$.
Interchanging the coordinates and the two components gives the
corresponding field in $Q_3$.

\subsection{How does the choice of flux affect refinement?}
For each proposed correction $q$, the solver checks the normal
traces symbolically and differentiates the submitted components.
It then reconstructs $p_h$ and evaluates the full
bound~\eqref{eq:afem-bound}. Both constructions lead to products
of polynomials and exponentials with complex affine exponents,
which we integrate analytically on each triangle. If the bound
improves, the solver keeps the formula and updates $u_h$ and $p_h$
after each refinement.

\begin{figure}
\centering
\begin{tikzpicture}
  \node[anchor=south west,inner sep=0pt] (meshes) at (0,0)
    {\includegraphics[width=.98\linewidth]{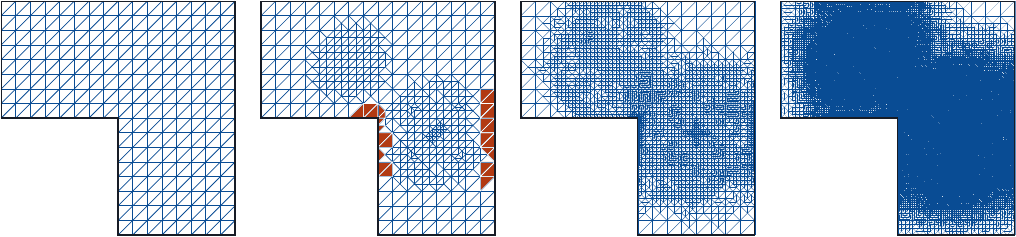}};
  \begin{scope}[x={(meshes.south east)},y={(meshes.north west)}]
    \foreach \i/\n in {0/161,1/378,2/{2\,500},3/{60\,026}}{
      \node[align=center,text=dnInk] at ({(.25+1.1*\i)/4.3},.25)
        {$\n$\\[-1pt]\footnotesize free DOFs};
    }
  \end{scope}
\end{tikzpicture}
\caption{Adaptive meshes for the layer construction, initially and
after $2$, $6$ and $11$ refinements. The second panel highlights
the $25$ triangles marked for refinement when the solver first uses
the proposed flux. The final mesh meets the $0.5\%$ tolerance.}
\label{fig:afem-meshes}
\end{figure}

On the mesh of $819$ triangles, both constructions reduce the
relative bound from $35.6\%$ to $6.84\%$ without changing $u_h$.
As a result, we mark only $25$ of the $819$ triangles for
refinement, compared with $123$ for the conventional flux.
Figure~\ref{fig:afem-meshes} shows the marked triangles and the
subsequent refinement near the reentrant corner and the two heat sources.

Assuming that the solver waits for the reply before resuming the
computation, we estimate a median JIT time of $19.09$ seconds, compared with
$325.87$ seconds for conventional refinement (Table~\ref{tab:afem}).
The solver times include assembly, solves, flux reconstruction,
error estimation and refinement. We evaluate the bounds in
floating-point arithmetic without accounting for rounding errors.

\begin{table}[H]
\centering
\caption{Adaptive FEM at a relative tolerance of $0.5\%$.
Times are in seconds. For Reuse, we supply each saved reply
unchanged after two refinements. Speedups are relative to the single conventional run.}
\label{tab:afem}
\smallskip
\begin{tabular}{@{}llrrrrr@{}}
\toprule
Method & Flux used & Time to reply & Total & Free DOFs & Bound (\%) & Speedup\\
\midrule
PRE & Conventional & --- & 325.87 & $2\,962\,634$ & 0.400 & $1.00\times$\\
\midrule
JIT 1 & split & 13.75 & 17.50 & $122\,531$ & 0.456 & $18.62\times$\\
JIT 2 & layer & 15.37 & 20.40 & $60\,026$ & 0.497 & $15.97\times$\\
JIT 3 & layer & 14.08 & 19.09 & $60\,026$ & 0.497 & $17.07\times$\\
\midrule
Reuse 1 & split & --- & 3.75 & $122\,531$ & 0.456 & $86.83\times$\\
Reuse 2 & layer & --- & 5.04 & $60\,026$ & 0.497 & $64.66\times$\\
Reuse 3 & layer & --- & 5.01 & $60\,026$ & 0.497 & $65.05\times$\\
\bottomrule
\end{tabular}
\end{table}

With Reuse, the split flux takes $3.75$ seconds and the layer flux about
$5$ seconds. The extra cost of integrating the exponential terms
outweighs the saving of one refinement. The first reply uses the
computed temperature to choose the split. The layer construction
depends only on the geometry and the cooling coefficient, so the
same argument could also be found before the first solve.

\section{Optimization by certified restriction of the search domain}
\label{sec:optimization}

Consider the problem of minimizing $J(z)$ over a set $D$. Suppose the
optimizer has evaluated $J$ at $z_1,\ldots,z_k$ and let
$J_{\min}=\min_{1\leq i\leq k} J(z_i)$. After every $n$ optimization
steps we ask the reasoning model to find a smaller set $D'\subset D$
and prove that
\begin{equation}\label{eq:exclude}
  J(z)>J_{\min}\qquad\text{for all }z\in D\setminus D'.
\end{equation}
The optimizer can then restrict its search to $D'$. The strict inequality
preserves every global minimizer, including ties. A proof remains useful
if the optimizer finds a better point while waiting for the reply,
since the incumbent value can only decrease.

An evaluation of $J$ may itself require the numerical solution of a
partial differential equation. In this case we use verified upper
bounds $U_i\geq J(z_i)$ and replace $J_{\min}$ on the right of
\eqref{eq:exclude} by $U=\min_i U_i$. Since $U\geq J_{\min}$, the
resulting test is sufficient for exclusion. 

\begin{algorithm}[H]
  \caption{JIT for optimization by certified domain restriction}
  \label{alg:restrict}
  \begin{algorithmic}[1]
    \Require Objective $J$, initial domain $D$, batch size $n\geq 1$
    \Ensure Best verified incumbent and a set containing every minimizer
    \State $S\gets D$, $U\gets+\infty$
    \Repeat
      \State Take up to $n$ optimization steps in $S$, recording trial points and upper bounds
      \State Update $U$ and its attaining trial point $\widehat z$ using all evaluations so far
      \State Ask the reasoning model $\mathcal{R}$ for $S'\subset S$ and a proof of $J(z)>U$ on $S\setminus S'$
      \If{the proof is verified}
        \State $S\gets S'$
      \EndIf
    \Until{the stopping criterion is met or the evaluation budget is exhausted}
    \State \Return $(\widehat z,U,S)$
  \end{algorithmic}
\end{algorithm}

\subsection{Material layout in the unit cube}
\label{sec:cube}
We apply Algorithm~\ref{alg:restrict} to a three-dimensional Poisson
problem with the conductivity field $a$ as the design variable. We ask
whether a reasoning model can use the first temperature field
computed on a fine grid to exclude other layouts before the
optimizer evaluates them.

We partition $\Omega=(0,1)^3$ into $3\times2\times2$ congruent blocks
$B_{ijk}$, numbered $4i+2j+k$, starting at zero in each coordinate.
The conductivity $a$ takes the value $6$ in six blocks and $1$ in
the other six. The design set $D$ therefore contains $\binom{12}{6}=924$
layouts. For each $a\in D$, the temperature $u_a$ solves
\[
 -\nabla\cdot(a\nabla u_a)=f\quad\text{in }\Omega,\qquad
 f(x,y,z)=(1+x)(1+y)(1+2z).
\]
We impose zero Dirichlet boundary conditions at the face $x=0$ and zero Neumann boundary conditions at all other faces. 

As a quantity of interest, thermal compliance $(f,u_a)$ measures the temperature
weighted by the heat source. We use NGSolve~\cite{NGSolve} on an
interface-fitted grid of $m^3$ cubes. Let $X_m$ be the space of
continuous, piecewise trilinear functions that vanish on the cooled
face. We write
\[
 A_a(v,w):=(a\nabla v,\nabla w),\qquad
 \|w\|_a^2:=A_a(w,w),\qquad \ell(w):=(f,w) .
\]
The discrete temperature $u_{a,m}\in X_m$ satisfies
$A_a(u_{a,m},w)=\ell(w)$ for all $w\in X_m$. Testing with $u_{a,m}$
allows us to write the discrete optimization problem as
\[
 \min_{a\in D} J_m(a),\qquad J_m(a):=\ell(u_{a,m})=\|u_{a,m}\|_a^2 .
\]
We use a multilevel optimization strategy. First we minimize $J_{18}$
on a coarse grid. We then evaluate the resulting layout on the
$54^3$ fine grid and try to certify that it also minimizes $J_{54}$.
All $923$ competing layouts must be considered afresh, since their
thermal compliance can change under refinement.

\subsection{Certifying a layout}
\label{sec:certify-layout}
For any test function $v\in X_m$, expanding the square and using
$A_a(u_{a,m},v)=\ell(v)$ yields
\[
 L_v(a):=2\ell(v)-\|v\|_a^2
 =J_m(a)-\|u_{a,m}-v\|_a^2\leq J_m(a).
\]
The closer $v$ is to $u_{a,m}$ in the energy norm, the sharper the
lower bound. Halving the error reduces the gap by a factor of four.
The optimal choice $v=u_{a,m}$ requires the very solve we wish to
avoid. Any test function $v$ with $L_v(a)>U$ serves as a certificate
for excluding the layout $a$. Indeed, the verifier can then conclude
that $J_m(a)>U$ directly from the lower bound.

We can reuse $v$ across layouts. If $a_b$ is the conductivity on
block $B_b$, then $\|v\|_a^2=\sum_{b=0}^{11}a_b
\int_{B_b}|\nabla v|^2$. Once we know $\ell(v)$ and the twelve
block energies, testing another layout requires only a weighted sum.

For an upper bound, let $v\in X_m$ be the computed temperature and
set $e=u_{a,m}-v$. Since we seek to certify the discrete compliance
$J_m(a)$, it suffices to bound the residual
$r(w):=\ell(w)-A_a(v,w)=A_a(e,w)$ on $X_m$. Indeed,
\[
 J_m(a)-L_v(a)=\|e\|_a^2=r(e).
\]
Let $(\varphi_i)_i$ be the nodal basis of $X_m$ and set
$r_i=r(\varphi_i)$. For $w=\sum_i w_i\varphi_i$, Cauchy--Schwarz gives
\[
 |r(w)|^2=\Big|\sum_i r_i w_i\Big|^2
 \leq \Big(\sum_i r_i^2\Big)\Big(\sum_i w_i^2\Big).
\]
A standard scaling argument shows $\sum_i w_i^2\leq (6m)^3\|w\|_{L^2(\Omega)}^2$.
Since $w$ vanishes on the cooled face, Friedrichs' inequality in the
$x$-direction yields
\[
 \|w\|_{L^2(\Omega)}^2\leq \tfrac12\|\partial_x w\|_{L^2(\Omega)}^2
 \leq \tfrac12\|w\|_a^2,
\]
where we used $a\geq 1$. Taking $w=e$ gives the computable bound
\begin{equation}\label{eq:cube-bound}
 L_v(a)\leq J_m(a)\leq L_v(a)+108m^3\sum_i r_i^2 .
\end{equation}
We round nodal values to multiples of $2^{-30}$ and combination
coefficients to multiples of $2^{-24}$ so that the verifier can
check the bounds using integer arithmetic.

\medskip
\noindent\emph{The question to the reasoning model.}
After the first fine-grid solve, we ask Codex once for more test functions.
\emph{JIT (no wait)} continues immediately. \emph{JIT (bounded wait)}
allows a short pause.
We reproduce the full question and data from the first run of JIT (bounded wait) on the
$54^3$ mesh (Section~\ref{sec:outside-span}), adjusting only spacing
and line breaks. Here \texttt{T} denotes temperature and \texttt{u}
the first computed state.
\begin{Verbatim}[fontsize=\footnotesize,baselinestretch=0.94,frame=lines,framesep=5pt,rulecolor=\color{black!45}]
You are a mathematical advisor in a running 3D thermal optimization. Propose up to 12 analytic trial fields
to help prove that expensive candidate solves can be skipped. Reply promptly. Do not call tools. Read only
the attached numerical summary. No code and no external actions.

On the unit cube (x,y,z), -div(a grad T)=(1+x)(1+y)(1+2z); T=0 at x=0 and the other faces are insulated. The
goal is to minimize source-weighted temperature (compliance) over the 924 material layouts on a 3 by 2 by 2
uniform partition. Exactly six blocks have conductivity 6 and the others 1. Block number is 4*i+2*j+k, with
i,j,k starting at zero in x,y,z order. Numerical values from the first solve u follow, with nodal samples at
block corners. All other solves are still unknown to you.

We already have an optimizer that recombines all computed states. It can certify designs by testing the
energy inequality with any linear combination of those states and YOUR new functions. Discover useful
spatial structure in this problem and construct functions outside the current space. Favor independent
fields capturing how the temperature changes as the conducting material moves. You decide the mathematical
strategy. Give a brief mathematical justification and a list of expressions.

The verifier accepts only pointwise formulas using lower-case x,y,z,u,pi, finite numeric literals, + - * /
(division by a constant), **2 or **3, parentheses, abs, sin, cos, min and max of two fields, flip_y(field)
or flip_z(field) for reflection of coordinates, and swap(field) for interchanging y,z. Products use explicit
*. Each string is a separate formula, no assignments. At most 220 characters per formula. Fields should
vanish at x=0. We enforce the zero trace, interpolate trilinearly, and check every exclusion independently.
Any formula the checker cannot interpret is ignored.

{
  "mesh": 54, "design": 483, "conductivities": [1, 6, 6, 6, 1, 6, 6, 6, 1, 1, 1, 1],
  "compliance_upper": 2.0670212516457163,
  "block_means": [
      0.1726931, 0.1442765, 0.1371645, 0.1484536, 0.4536453, 0.3751128,
      0.3567602, 0.3854787, 0.6944488, 0.6837771, 0.6420503, 0.7411682],
  "block_gradient_energies": [
      0.08481678279406223, 0.057555631986385705, 0.05218453150913405, 0.060746188337243476,
      0.06287500486088868, 0.025487723707860215, 0.02316481909531795, 0.027619803531181625,
      0.03786182523901089, 0.12215463585998165, 0.10528438354279353, 0.17347643033932653],
  "nodal_samples": [
      [[0.0,0.0,0.0],[0.0,0.0,0.0],[0.0,0.0,0.0]],
      [[0.3692541,0.2841613,0.2691909],[0.2683607,0.2770962,0.2819162],[0.2500311,0.27251,0.2947449]],
      [[0.6366168,0.4847553,0.4418423],[0.4582269,0.4643068,0.4682928],[0.4073371,0.4512806,0.4949457]],
      [[0.7562727,0.7660787,0.788534],[0.7224639,0.7968849,0.8747558],[0.7055951,0.8334818,0.9614223]]]
}
\end{Verbatim}
In the JIT runs, the solver adds a reflected or permuted field only
if Codex explicitly proposes it. After each solve the verifier chooses
a linear combination of the computed states and any accepted fields
separately for each remaining layout. The proof of exclusion uses only
the resulting nodal vectors and is independent of the model's justification.

\subsection{Timing protocol}
\label{sec:timing}
On the $18^3$ grid we start with blocks $0,\ldots,5$ at high
conductivity and use the fixed transformations described below.
All methods start the fine-grid search with the same coarse-grid
minimizer.
After each solve we evaluate lower bounds for the remaining layouts
and try the one with the smallest estimated bound next. Deriving
the bounds in Section~\ref{sec:certify-layout} is part of PRE.
All methods build on the same state span (see below). The first two methods
rely on PRE alone because the rules for constructing the test space
from the computed states are fixed before the run.
\begin{itemize}
 \item \emph{State span (PRE).} Let $u_i\in X_m$ denote the temperature
 from the $i$th solve after rounding its nodal values. After $k$
 solves we set $V=\operatorname{span}\{u_1,\ldots,u_k\}$. For each
 untried layout $a$, maximizing $L_v(a)$ over $v\in V$ amounts to
 minimizing $\|u_{a,m}-v\|_a$ by Section~\ref{sec:certify-layout}.
 The error is therefore orthogonal to $V$ in the energy inner
 product. Hence the best test function $v\in V$ satisfies
 \[
   A_a(v,w)=\ell(w)\qquad\text{for all }w\in V .
 \]
 Writing $v=\sum_{j=1}^k c_j u_j$ gives the $k\times k$ Galerkin
 system
 \[
   G_a c=b_V,\qquad (G_a)_{ij}=A_a(u_j,u_i),\qquad (b_V)_i=\ell(u_i).
 \]
 The reduced load $b_V$ is common to all candidates. We assemble
 $G_a$ as a weighted sum of the twelve precomputed block matrices
 with entries $\int_{B_b}\nabla u_j\cdot\nabla u_i$.
 \item \emph{Fixed transformations (PRE).} Enlarge the state span immediately
 with the seven other images of the first state under reflections
 and interchange of the two transverse coordinates.
 \item \emph{JIT.} Ask Codex for up to twelve formulas. While the
 reply is pending, JIT (no wait) continues with the state span.
 JIT (bounded wait) pauses for at most the duration of the first
 solve before doing so.
 \item \emph{Reuse.} Starting from the same coarse-grid minimizer,
 run JIT (no wait) once on an intermediate $36^3$ grid. Reuse
 the resulting formulas on the fine grid.
\end{itemize}
At the first checkpoint with formulas available, JIT and Reuse
evaluate them with a restricted parser, interpolate the fields and
enforce zero values on the cooled face. All methods solve the same
Galerkin equations in the space $V$ enlarged by any additional
fields. Since the spanning functions may be linearly dependent,
we approximate the minimum-norm coefficient vector $G_a^\dagger b_V$,
where $G_a^\dagger$ denotes the Moore--Penrose pseudoinverse of $G_a$.

We run one single-threaded NGSolve process at a time with the
PARDISO direct solver. For each repetition we sum the wall times
on the two grids, from mesh construction through certification.
This includes assembly, solves, construction of the test space and
all exclusion checks. We exclude interpreter startup and archival
of certificates. We report the cost of the $36^3$ run separately.
In each JIT run, we ask the question in a fresh read-only
\texttt{codex exec} session (CLI 0.179.0, model \texttt{gpt-6.3-astra}).
The controller measures the time from sending the question to
receiving the reply. The solver checks for the reply after each solve.

\subsection{An example of the reasoning model's reply}
\label{sec:outside-span}
Consider the first run of JIT (bounded wait) on the $54^3$ grid.
The first solve took $38.3$ seconds. Codex replied in $14.5$ seconds,
so the optimizer could use the twelve proposed functions before
starting a second solve. To describe them, let
\[
 p(x)=\int_0^x\int_s^1 (1+t)\,dt\,ds
     =\tfrac32 x-\tfrac12 x^2-\tfrac16 x^3,\qquad
 h_i(x)=(1-|3x-i|)_+,\quad i=1,2 .
\]
The first three functions were $6p(\min\{x,i/3\})$ for $i=1,2,3$.
Their derivatives allow a different multiple of the integrated axial
load in each slab. The other nine were all products of one function
from each of the sets
\[
 \{h_1(x),h_2(x),1-\min\{1,3-3x\}^2\},\qquad
 \{\cos(\pi y),\cos(\pi z),\cos(\pi y)\cos(\pi z)\}.
\]
The cosine factors distinguish the transverse halves of the cube
and satisfy the insulation conditions on their outer faces.

\subsection{Optimal layout}
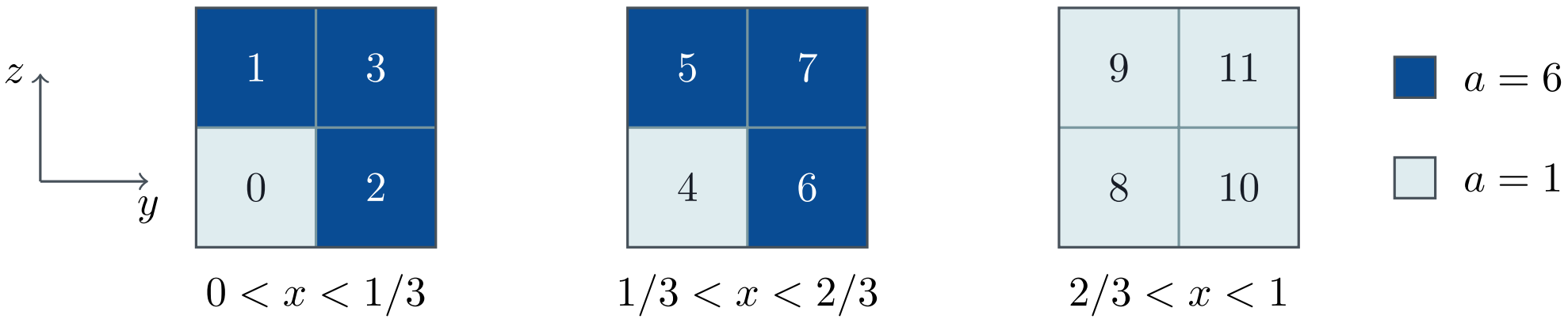
\begin{figure}
\centering
\begin{tikzpicture}[x=1cm,y=1cm,
  high/.style={fill=dnBlue},low/.style={fill=dnPale},
  frame/.style={draw=dnFrame,line width=0.6pt}]
 \draw[frame,->] (-1.3,0.55) -- (-0.4,0.55) node[below] {$y$};
 \draw[frame,->] (-1.3,0.55) -- (-1.3,1.45) node[left] {$z$};
 \foreach \slab/\name in {0/{0<x<1/3},1/{1/3<x<2/3},2/{2/3<x<1}}{
   \begin{scope}[xshift=\slab*3.6cm]
    \foreach \j in {0,1}{
      \foreach \k in {0,1}{
        \pgfmathtruncatemacro{\blockid}{4*\slab+2*\j+\k}
        \pgfmathtruncatemacro{\high}{(\slab<2)&&(\j+\k>0)}
        \ifnum\high=1
           \fill[high] (\j,\k) rectangle ++(1,1);
           \node[white] at (\j+0.5,\k+0.5) {\blockid};
        \else
           \fill[low] (\j,\k) rectangle ++(1,1);
           \node[dnInk] at (\j+0.5,\k+0.5) {\blockid};
        \fi
      }
    }
    \draw[dnSteel,line width=0.6pt] (0,1)--(2,1) (1,0)--(1,2);
    \draw[frame] (0,0) rectangle (2,2);
    \node[below] at (1,-0.1) {$\name$};
   \end{scope}
 }
 \filldraw[frame,high] (10,1.25) rectangle ++(0.34,0.34);
 \node[right] at (10.45,1.42) {$a=6$};
 \filldraw[frame,low] (10,0.41) rectangle ++(0.34,0.34);
 \node[right] at (10.45,0.58) {$a=1$};
\end{tikzpicture}
\caption{The certified minimizer on the coarse and fine grids. The three
cross sections run from the cooled face to the insulated end.
Numbers identify the material blocks.}
\label{fig:layout}
\end{figure}

All searches identified the same six high-conductivity blocks,
$\{1,2,3,5,6,7\}$. In each of the first two slabs, only the quarter
with the smallest load has low conductivity. In the last slab all
four blocks have low conductivity (Figure~\ref{fig:layout}). The
minimum compliance was $2.06316528$ on the $18^3$ grid and
$2.06702125$ on the $54^3$ grid, rounded to eight decimal places.

\subsection{Time to certification}
\label{sec:time-certification}
\begin{figure}
\centering
\includegraphics[width=.95\linewidth]{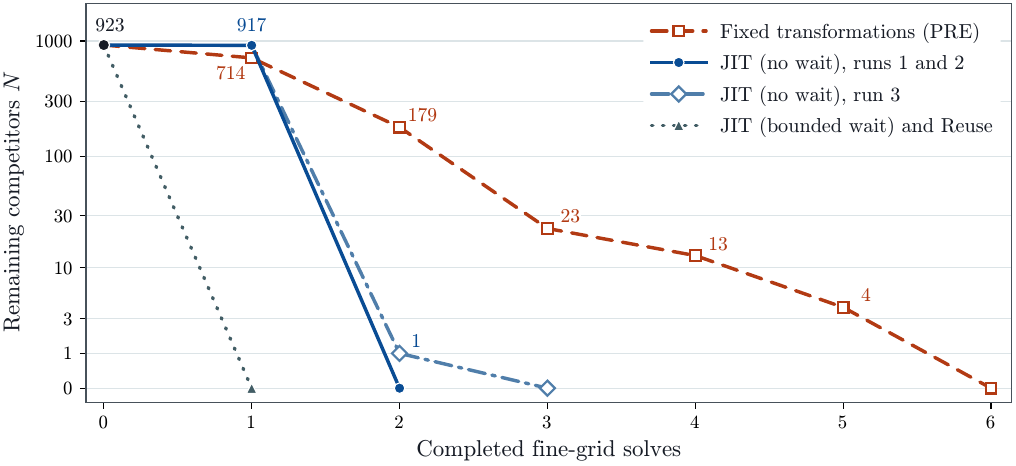}
\caption{Number $N$ of competitors remaining after each fine-grid
solve. All methods start with $923$ competitors and stop at $N=0$.}
\label{fig:eliminations}
\end{figure}

The coarse-grid search took four solves and about $0.64$ seconds.
Since its minimizer was also optimal on the fine grid, every
fine-grid solve after the first served only to prove optimality.
With fixed transformations, $714$ competitors survived the first
fine-grid solve and five further solves were needed.
Table~\ref{tab:wait} shows how JIT and PRE perform in this experiment and Figure~\ref{fig:eliminations} visualizes the elimination of layouts for the different methods.
We ran each method three times, with a fresh Codex session for each JIT run.

\begin{table}[H]
\centering
\caption{Time to certify the optimal layout. Wall times in seconds
include the coarse-grid search and any wait for a reply. Fine-grid
solve counts are given in run order. Speedups are relative to the
median time with fixed transformations.}
\label{tab:wait}
\smallskip
\begin{tabular}{@{}lrrrrrr@{}}
\toprule
Method & Fine-grid solves & Run 1 & Run 2 & Run 3 & Median & Speedup\\
\midrule
Fixed transformations (PRE) & $6,\,6,\,6$   & 235.49 & 234.15 & 235.31 & 235.31 & 1.00$\times$\\
JIT (no wait)          & $2,\,2,\,3$   &  81.38 &  79.10 & 118.31 &  81.38 & 2.89$\times$\\
JIT (bounded wait)     & $1,\,1,\,1$   &  55.49 &  53.14 &  57.18 &  55.49 & 4.24$\times$\\
Reuse                  & $1,\,1,\,1$   &  41.74 &  40.80 &  40.38 &  40.80 & 5.77$\times$\\
\bottomrule
\end{tabular}
\end{table}

\noindent\emph{Can a proof found by JIT be reused on a finer mesh?}
We can use JIT to discover a proof from low-accuracy information
in an inexpensive computation, then reuse the argument in
high-fidelity runs. A single proof search can thus serve a sequence
of refinements. At each refinement, the solver must verify any
assumptions that depend on the discretization.

Here the $36^3$ run produced the same twelve functions as in
Section~\ref{sec:outside-span}. We interpolated the formulas on
the $54^3$ grid, recomputed the Galerkin coefficients for each
candidate layout and checked $L_v(a)>U$ with the new stiffness
matrix and incumbent. One fine-grid solve sufficed. Even charging
Reuse for the entire $36^3$ run ($18.1$ seconds) gives a total of
$58.9$ seconds, about a quarter of the time needed with fixed
transformations.

\section{Navier--Stokes flow with a rapidly oscillating force}
\label{sec:flow}
We consider a non-stationary problem from fluid dynamics that
 drives two co-rotating vortices by the oscillating body force
\[
 f(t,x,y)=\bigl(0.12\cos(60t)+0.00004\sin(60t)\bigr)g(x,y),
 \qquad g(x,y)=(\sin y,0).
\]
On the periodic square $Q=(0,2\pi)^2$ we solve the Navier--Stokes
equations with viscosity $\nu=0.02$ up to time $T=150$,
\[
 \partial_t u+(u\cdot\nabla)u+\nabla p=\nu\Delta u+f,\qquad
 \operatorname{div}u=0\quad(0<t\le T),\qquad u(0)=u_0.
\]
The initial velocity $u_0$ is divergence-free and has zero mean.
Its vorticity is the sum of two periodized Gaussians centered at
$(\pm0.6,0)$, with the spatial mean subtracted.
Section~\ref{sec:oscillatory} gives the corresponding Fourier coefficients for a precise definition.

Even as the vortices decay, an adaptive integrator takes short steps
to resolve the oscillations of $f$. Can a single question to the
reasoning model reduce the cost of following these oscillations and eventually
allow us to skip the remaining time steps altogether?

\subsection{Description of PRE and JIT for this example}
\label{sec:oscillatory}
We discretize the equation with a Fourier--Galerkin method in space and an adaptive Runge-Kutta method in time.

\begin{figure}[htbp]
\centering
\includegraphics[width=.98\linewidth]{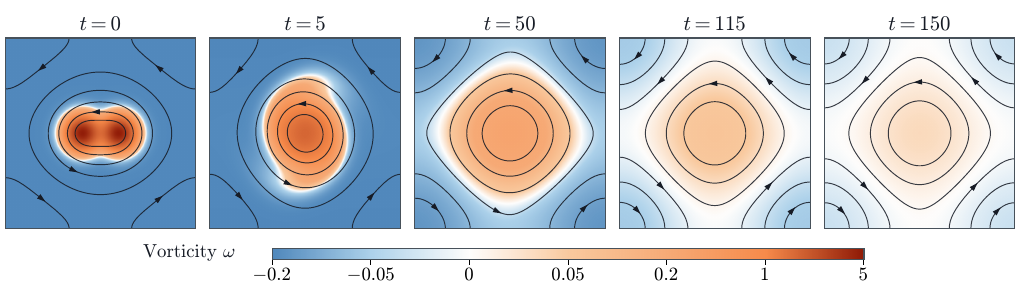}
\caption{Vorticity $\omega$ and instantaneous streamlines on the
periodic square $[-\pi,\pi]^2$. The common color scale is linear
between ticks. The solver changes variables at $t=50$ and switches
to the forced heat equation at $t=115$.}
\label{fig:flow-snapshots}
\end{figure}

\medskip
\noindent\emph{The Fourier--Galerkin space.}
For $\xi=(x,y)$ and $\Lambda=\{k\in\mathbb Z^2:0<|k|_\infty\le K\}$,
we seek the velocity in
\[
 X_K=\left\{v(\xi)=\sum_{k\in\Lambda}\widehat v_k e^{\mathrm i k\cdot\xi}
 \;\middle|\;
 \widehat v_k\in\mathbb C^2,\quad
 \widehat v_{-k}=\overline{\widehat v_k},\quad
 k\cdot\widehat v_k=0\quad(k\in\Lambda)\right\}.
\]
Omitting the zero mode enforces zero mean. Conjugate symmetry makes
$v$ real-valued, and orthogonality to each wave vector makes it
divergence-free. We write $\|v\|=\|v\|_{L^2(Q)}$. By Parseval's identity,
$\|v\|^2=\int_Q |v|^2=(2\pi)^2\sum_{k\in\Lambda}|\widehat v_k|^2$
for $v\in X_K$. Let $P$ be the $L^2(Q)$-orthogonal projection onto $X_K$.
Since $P\nabla p=0$, the Galerkin equation
for $u(t)\in X_K$ reads
\[
 \partial_t u-\nu\Delta u=F(t,u),\qquad
 F(t,u)=P\bigl(f(t)-(u\cdot\nabla)u\bigr).
\]
The solver stores the scalar vorticity $\omega=\partial_x u_2-\partial_y u_1$
and recovers the velocity from
$\widehat u_k=\mathrm i(k_2,-k_1)\widehat\omega_k/|k|^2$.
We initialize the Galerkin solution with $Pu_0$. The retained Fourier
coefficients of the initial vorticity are
\[
 \widehat\omega_k(0)=\frac{5\sigma^2}{\pi}\cos(0.6k_1)
 e^{-\sigma^2|k|^2/2},\qquad k\in\Lambda,\qquad \sigma=0.35.
\]
We use $K=85$ and evaluate products on a $256\times256$ grid.
Since $3K<256$, no aliasing affects the retained modes.
Figure~\ref{fig:flow-snapshots} shows the first JIT run. The two
vorticity peaks merge by $t=5$, and the maximum vorticity on the grid
falls from $4.82$ at $t=0$ to $0.0337$ at $t=150$.

\medskip
\noindent\emph{Time integration.}
Since $\Delta e^{\mathrm i k\cdot\xi}=-|k|^2 e^{\mathrm i k\cdot\xi}$,
each mode satisfies
$\partial_t\widehat u_k+\lambda_k\widehat u_k=\widehat F_k(t,u)$
with $\lambda_k=\nu|k|^2$. Over a step of length $h$ starting at
$t_n$, we multiply this equation by the integrating factor
$e^{\lambda_k s}$, where $s=t-t_n$. The product rule gives
\[
 z_k(s)=e^{\lambda_k s}\widehat u_k(t_n+s),\qquad
 z_k'(s)=e^{\lambda_k s}\widehat F_k(t_n+s,u(t_n+s))=:G_k(s,z(s)),
 \qquad 0\le s\le h.
\]
We apply Runge--Kutta time stepping to $z'=G(s,z)$ and recover
$\widehat u_k(t_n+s)=e^{-\lambda_k s}z_k(s)$ at each stage. Note that only exponentials with negative exponent appear in the final formula and thus pose no stability problems.
For $F=0$, $z$ is constant and the method reproduces the exact
diffusive decay for any $h$. The oscillating force still enters
through $F$ and must be resolved in time.

\medskip
\noindent\emph{Adaptive time stepping.}
We use the embedded Bogacki--Shampine $3(2)$ adaptive time stepping
method~\cite{BS}, which consists of two explicit
Runge--Kutta formulas of orders three and two. The pair is called
\emph{embedded} because the formulas combine the same stage derivatives
with different weights. Starting from $z^n=z(0)$, we compute
\[
 \begin{aligned}
 r_1&=G(0,z^n),\qquad
 r_2=G(\tfrac h2,z^n+\tfrac h2 r_1),\qquad
 r_3=G(\tfrac{3h}4,z^n+\tfrac{3h}4 r_2),\\
 z^{[3]}&=z^n+h(\tfrac29 r_1+\tfrac13 r_2+\tfrac49 r_3),
 \qquad r_4=G(h,z^{[3]}),\\
 z^{[2]}&=z^n+h(\tfrac7{24}r_1+\tfrac14 r_2+\tfrac13 r_3+\tfrac18 r_4).
 \end{aligned}
\]
We recover the two velocities at $t_n+h$ from
$\widehat u_k^{[j]}=e^{-\lambda_k h}z_k^{[j]}$ for $j=2,3$.
The difference $\eta=\|u^{[3]}-u^{[2]}\|$ estimates the local error of
the second-order formula. If $\eta\le\tau=2\pi\cdot10^{-6}$, we accept $u^{[3]}$.
Otherwise we retry the step from $t_n$ with a smaller $h$.
Since the leading term of the difference scales as $h^3$, we
multiply $h$ by $0.9(\tau/\eta)^{1/3}$, limiting this factor to
$[0.2,4]$ and using $4$ if $\eta=0$. We also impose
$hK\max_{\rm grid}(|u_1|+|u_2|)\le1$ and shorten steps to reach
the output times $0,5,\ldots,150$.

An alternative we do not pursue here is adaptive refinement of the time
grid, as in the explicit~\cite{FNN} and implicit~\cite{FN} ODE solvers.
See also~\cite{FHN} for optimal time-stepping of linear parabolic problems.

\subsection{JIT reasoning}
We use JIT to reduce the cost of resolving the oscillatory force
and to certify when we can neglect nonlinear convection and solve
a linear heat equation instead.

\noindent\emph{The question to the reasoning model.}
At $t=50$, after $9\,127$ steps, the solver asks Codex for a change
of variables $u=w+L$ that removes the additive force and for a set
$S$ of at most ten pairs $\{k,-k\}$ whose interactions merit explicit
evaluation in the error estimate derived in Section~\ref{sec:flowerr} below. With the question, the solver
sends the equation, the force, the step and rejection counts and
the Fourier coefficients of the 24 mode pairs of largest vorticity
amplitude.

The model may specify $L$ as a sum of up to eight products of spatial
and temporal sines or cosines with integer frequencies and rational
vector coefficients. The solver checks $\operatorname{div}L=0$ and
$\partial_t L-\nu\Delta L=f$ coefficient by coefficient in rational
arithmetic. If the check fails, direct integration continues.

In each of three independent JIT runs, Codex proposed the correction
\[
 L(t)=\alpha(t)g,\qquad \alpha(t)=\delta\sin(60t),\qquad \delta=1/500.
\]
Indeed, $-\Delta g=g$, $60\delta=0.12$ and $\nu\delta=0.00004$.
The solver subtracts $L(50)$ from the current velocity and continues
with
\[
 \partial_t w-\nu\Delta w
 =-P\bigl(((w+L)\cdot\nabla)(w+L)\bigr).
\]
This change of variables is exact. The oscillation now enters only
through convection, with amplitude $\delta$ in the velocity. We apply
the same integrating factor and Runge--Kutta pair to $w$, reconstructing
$u=w+L$ at each stage and output time. Since both endpoint approximations
use the same $L(t_n+h)$, the correction cancels in their difference.

\subsection{Error estimate for neglecting convection}\label{sec:flowerr}
Van Opstal et al.~\cite{vanOpstal} used an a posteriori estimate of
the error in a quantity of interest to decide where in the domain
the Stokes equations suffice and where convection must be retained.
Here we ask at what time we can neglect convection for the rest
of the simulation.

At an output time $t$ let $U$ be the computed velocity. If we drop
convection, we can solve the forced heat equation explicitly for all
remaining times $t+s$ by setting
\[
 W=U-L(t),\qquad V(s)=e^{\nu s\Delta}W,\qquad v(s)=V(s)+L(t+s).
\]
Each output requires only a diagonal multiplication in Fourier space
and the addition of the shear. Let $u_*(s)$ denote the exact Galerkin
solution of the forced Navier--Stokes equations at time $t+s$ started
from $U$ at time $t$. We seek to certify
\begin{equation}\label{eq:heat-goal}
  \max_{0\le s\le H}\|u_*(s)-v(s)\|\le\varepsilon,
  \qquad H=T-t,\qquad\varepsilon=2\pi\cdot10^{-3}.
\end{equation}
We use $\eta$ to choose the size of a single time step.
Inequality~\eqref{eq:heat-goal} bounds the additional error of dropping
convection over the whole remaining interval. The error already
present in $U$ and the spatial discretization error are separate.

\medskip
Let $\psi$ be the mean-free stream function of $W$, so that
$W=(\partial_2\psi,-\partial_1\psi)$ and $\omega=-\Delta\psi$ is its
vorticity. Since
\[
 (W\cdot\nabla)W=\nabla(|W|^2/2)+\omega\nabla\psi,
\]
we can subtract $c\psi\nabla\psi$ for any constant $c$ without
changing the projection under $P$. Choose $c$ to minimize
$\|\omega-c\psi\|$. For $A\subseteq\Lambda$ set
\[
 B_A=\sum_{k\in A}|k|\,|\widehat\psi_k|,\qquad
 C_A^2=(2\pi)^2\sum_{k\in A}(|k|^2-c)^2|\widehat\psi_k|^2 .
\]
Along $V$, both $\nabla\psi$ and $\omega-c\psi$ evolve by the heat
equation. Each mode decays at least as fast as $e^{-\nu s}$, so
\begin{equation}\label{eq:flow-defect}
 \|P((V(s)\cdot\nabla)V(s))\|\le D_V e^{-2\nu s},
 \qquad D_V=B_\Lambda C_\Lambda .
\end{equation}

\medskip
The stream function $\chi=-\cos y$ of $g$ satisfies $-\Delta\chi=\chi$.
The shear has zero self-convection. In the mixed term, subtracting
the gradient of $\alpha(t+s)\chi e^{\nu s\Delta}\psi$ leaves
\[
 \alpha(t+s)P\bigl((e^{\nu s\Delta}(\omega-\psi))\nabla\chi\bigr)
\]
after projection. Since $\omega-\psi$ has no modes with $|k|^2=1$
and $\|\nabla\chi\|_\infty=1$, we obtain
\[
 \|P((v(s)\cdot\nabla)v(s))\|\le D e^{-2\nu s},\qquad
 D=D_V+\delta\|\omega-\psi\|.
\]
For fixed $W$, the shear enters this bound only through its
velocity amplitude $\delta$, independently of the frequency.

\medskip
We follow the standard relative energy argument for the Navier--Stokes
equations (see, e.g.,~\cite[Proof of Theorem~1, Step~3]{Lasarzik}).
The force cancels in the equation for $u_*-v$. Testing with $u_*-v$
and using incompressibility and the Poincar\'e inequality yields,
for $y(s)=\|u_*(s)-v(s)\|$,
\[
 y'\le (a(s)-\nu)y+D e^{-2\nu s},\qquad y(0)=0,\qquad
 a(s)=\frac{\delta}{2}+\frac12\sum_{k\in\Lambda}
 |k|^2|\widehat\psi_k|e^{-\nu |k|^2s}.
\]
Here $a$ bounds the operator norm of the symmetric velocity gradient
of $v$. The shear contributes at most $\delta/2$. For the remaining
modes the factor $1/2$ follows from the orthogonality of each
velocity coefficient to its wave vector.

Applying Gronwall's inequality to $e^{\nu s}y(s)$ yields
$y(s)\le (D/\nu)\exp(\int_0^s a(r)\,dr)\,e^{-\nu s}(1-e^{-\nu s})$.
Bounding the integral by its value at $H$ and maximizing the remaining
factor gives the test used by the solver,
\begin{equation}\label{eq:heat-test}
 \max_{0\le s\le H} y(s)
 \le \frac{D}{\nu}\exp\left(\int_0^H a(r)\,dr\right)x(1-x),
 \qquad x=\min\{1/2,1-e^{-\nu H}\}.
\end{equation}
At each output time from $t=50$ onwards the solver recomputes this
bound from the current state. As soon as it certifies~\eqref{eq:heat-goal},
the solver returns the forced heat solution at all subsequent output times.

\medskip
\noindent\emph{Which interactions matter?}
The right-hand side of~\eqref{eq:heat-test} is proportional to
$D=D_V+\delta\|\omega-\psi\|$. A sharper bound on $D_V$ can therefore
certify the switch at an earlier checkpoint. The estimate
in~\eqref{eq:flow-defect} bounds the two factors in
$(\omega-c\psi)\nabla\psi$ separately, using
$\|\omega-c\psi\|=C_\Lambda$ and $\|\nabla\psi\|_\infty\le B_\Lambda$.
The product $B_\Lambda C_\Lambda$ uses only the magnitudes of the
Fourier coefficients. It therefore misses cancellations between
large contributions to the same output mode.

The derivation of the error bound is part of PRE. In its reply to
the question at $t=50$, Codex proposes a subset $S\subseteq\Lambda$ of at most
ten conjugate pairs $\{k,-k\}$. At each checkpoint the solver uses
the current coefficients to evaluate interactions within $S$ explicitly.
The Galerkin set $\Lambda$ stays fixed. All its modes remain in the
velocity approximation. Note that setting $S=\Lambda$ would result in an enormous number of possible interactions (e.g., $\binom{29\,240}{2}\geq 427\cdot 10^{6}$ for $K=85$).

Consider two distinct modes $p,q\in S$ with $k=p+q\in\Lambda$.
Taking the curl of the convection term and adding the contributions
from $(p,q)$ and $(q,p)$ gives, up to sign,
\[
  \det(p,q)(|q|^2-|p|^2)\widehat\psi_p\widehat\psi_q
  \,e^{-\nu(|p|^2+|q|^2)s}.
\]
Thus for $p=(1,0)$ and $q=(0,1)$ the two contributions to $(1,1)$
cancel exactly, regardless of their amplitudes. More generally, we
group all contributions with the same output $k$ and decay rate
$\nu(|p|^2+|q|^2)$. Only after summing each group do we take its
absolute value. To pass from the curl to the projected convection
term, we divide the sum of these magnitudes by $|k|$, evaluate at $s=0$, and denote
the result by $d_k$. Since all decay
rates are at least $2\nu$, the $k$th coefficient of the projected
convection from these interactions has magnitude at most
$d_k e^{-2\nu s}$. With $D_S=2\pi(\sum_k d_k^2)^{1/2}$ and
$R=\Lambda\setminus S$, we replace $D_V$ in~\eqref{eq:flow-defect} by
\[
  \min\{B_\Lambda C_\Lambda,\ D_S+B_\Lambda C_R+B_R C_S\}.
\]
The last two terms bound all interactions involving at least one
mode in $R$. A good choice of $S$ captures the dominant modes of
both factors, making $B_R$ and $C_R$ small, and groups together
modes whose interactions cancel, keeping $D_S$ small.
For instance, at $t=115$ the four modes
with $|k|=1$ accounted for $95\%$ of $B_\Lambda$ in the JIT runs.
Including all four in $S$ removes their contribution to $B_R$,
while their mutual interactions contribute zero to $D_S$.

\subsection{Measuring the JIT speedup}
We compare three methods. \emph{Direct} integrates the original
forced equation up to $T$. With \emph{JIT}, the solver integrates
directly up to $t=50$, waits for the model's reply and applies the
verified change of variables. With \emph{Reuse}, we follow the strategy
of Section~\ref{sec:time-certification}. We take both $L$ and $S$
from the first JIT run on this problem and apply $L$ at $t=0$.
Both JIT and Reuse first test the heat approximation at $t=50$.

We run each method three times from the initial data, with a fresh
\texttt{codex exec} session in each JIT run as in Section~\ref{sec:timing}.
We time the complete integration including all rejected steps,
the wait for the model's reply, verification and output evaluation.
With Reuse, the solver uses the saved reply without asking the
reasoning model again.
We compare velocities at all output times against
a separate solution of the transformed nonlinear equation on the
same grid, with local tolerance $2\pi\cdot10^{-9}$ and step size at most
$0.003$, giving at least 34 steps per forcing period.

All three replies selected the same ten pairs for $S$. They comprise
all pairs with $|k|^2=1,2,4,8$ and the two pairs represented by
$(1,2)$ and $(2,-1)$. In each JIT run the bound in~\eqref{eq:heat-test}
fell from $9.51\cdot10^{-3}$ at $t=110$ to $5.67\cdot10^{-3}$ at
$t=115$, the first checkpoint at which the test succeeded.
At the same saved state, using $B_\Lambda C_\Lambda$ alone for
$D_V$ gave a bound of $1.61\cdot10^{-2}$, above the tolerance
$2\pi\cdot10^{-3}$. Accounting for the selected interactions thus
allowed the solver to certify the switch at this checkpoint.

\begin{figure}
\centering
\begin{tikzpicture}
\pgfplotsset{
 oscillatory/.style={dn axis,
   xlabel={Time $t$},xmin=-3,xmax=153,xtick={0,25,50,75,100,115,150},
   legend style={/tikz/every even column/.append style={column sep=18pt}}},
 jitflow/.style={dn jit,mark repeat=3,mark phase=1},
 directflow/.style={dn baseline,mark repeat=3,mark phase=2},
 reuseflow/.style={dn reuse,mark repeat=3,mark phase=3}}
\begin{axis}[oscillatory,name=counts,ymin=-0.75,ymax=30.75,ytick={0,5,...,30},
 ylabel={Accepted steps (thousands)}]
 \draw[dnSteel,densely dotted] (axis cs:50,0)--(axis cs:50,30);
 \draw[dnSteel,densely dotted] (axis cs:115,0)--(axis cs:115,30);
 \addplot[jitflow] table[x=t,y expr=\thisrow{live_steps}/1000,col sep=comma]
   {figures/history.csv};
 \addlegendentry{JIT}
 \addplot[directflow] table[x=t,y expr=\thisrow{direct_steps}/1000,col sep=comma]
   {figures/history.csv};
 \addlegendentry{Direct}
 \addplot[reuseflow] table[x=t,y expr=\thisrow{reuse_steps}/1000,col sep=comma]
   {figures/history.csv};
 \addlegendentry{Reuse}
\end{axis}
\begin{semilogyaxis}[oscillatory,dn right=counts,
 ylabel={$L^2(Q)$ velocity difference},skip coords between index={0}{1}]
 \addplot[jitflow] table[x=t,y expr=2*pi*\thisrow{live_difference},col sep=comma]
   {figures/history.csv};
 \addplot[directflow] table[x=t,y expr=2*pi*\thisrow{direct_difference},col sep=comma]
   {figures/history.csv};
 \addplot[reuseflow] table[x=t,y expr=2*pi*\thisrow{reuse_difference},col sep=comma]
   {figures/history.csv};
\end{semilogyaxis}
\end{tikzpicture}
\caption{Cumulative accepted steps (left) and $L^2(Q)$ norms of the
velocity differences from the reference (right) on the $256^2$ grid.
JIT and direct integration coincide until $t=50$, when the solver
sends its question to the reasoning model.
JIT and Reuse both switch to heat evolution at $t=115$.}
\label{fig:oscillatory}
\end{figure}
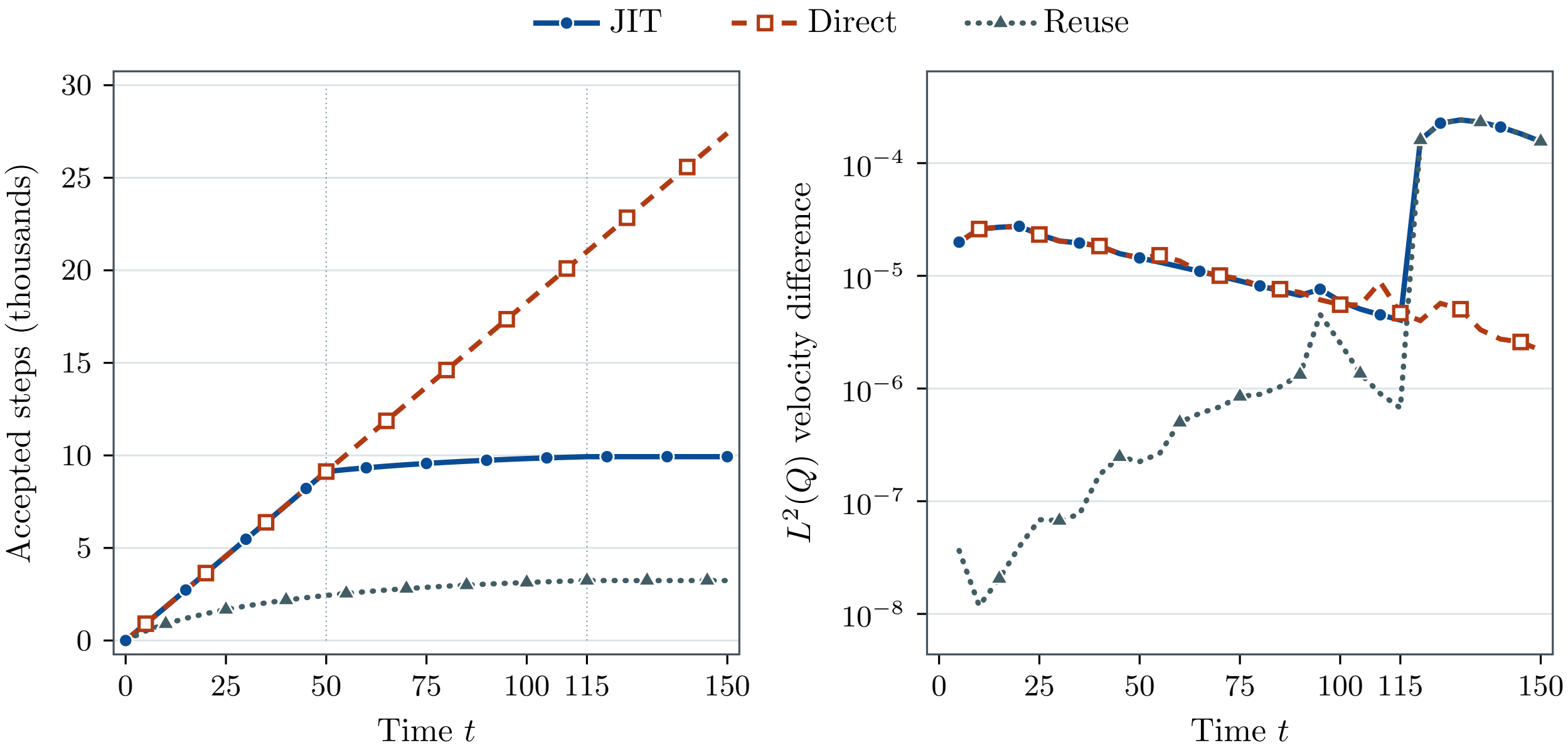

Between $t=50$ and $t=115$, direct integration required $11\,883$
steps. The transformed equation required only $804$
(Figure~\ref{fig:oscillatory}). In each
JIT run the solver reached $t=115$ in less than $60$ seconds,
including the wait for the reply. Direct integration took more than $100$ seconds
to reach the same point.

How much work could the heat approximation alone save? We applied
the first JIT reply to the saved states of the direct integrator, keeping
the original variables until the switch. The first successful test
was again at $t=115$. The final $6\,400$ steps accounted for $23.3\%$ of all
direct steps and took between $31.17$ and $31.82$ seconds.

\begin{table}[H]
\centering
\caption{Oscillatory forcing. Wall times in seconds for three
independent integrations per method. The JIT times include the
$10.99$, $9.93$ and $9.70$ seconds spent waiting for the respective replies. Step counts
were identical across repetitions of each method. Speedups are
relative to the median time for direct integration.}
\label{tab:forced}
\begin{tabular}{@{}lrrrrrrr@{}}
\toprule
Method & Accepted & Rejected & Run 1 & Run 2 & Run 3 & Median & Speedup\\
\midrule
Direct           & $27\,410$ & $6\,454$ & 134.61 & 137.87 & 136.49 & 136.49 & 1.00$\times$\\
JIT              & $9\,931$  & $2\,121$ & 58.72 & 59.16 & 58.64 & 58.72 & 2.32$\times$\\
Reuse            & $3\,239$  & $0$      & 13.18 & 13.42 & 13.23 & 13.23 & 10.32$\times$\\
\bottomrule
\end{tabular}
\end{table}

\noindent\emph{Accuracy of the switch.}
For both JIT and Reuse we verified separately by interval arithmetic that
the additional error from dropping convection at $t=115$ is below
$5.67\cdot10^{-3}$ throughout the remaining interval. This bound
starts from the computed state at the switch. To assess the full
computation, we also compare all 31 outputs with the reference
solution. The maximum velocity differences were $2.42\cdot10^{-4}$
for JIT, $2.41\cdot10^{-4}$ for Reuse and $2.75\cdot10^{-5}$
for direct integration. JIT and Reuse both attained their
largest sampled difference at $t=130$.

\bibliographystyle{amsplain}
\bibliography{deductive-numerics}

\end{document}